\documentclass[10pt]{amsart}
\usepackage{amsmath}
\usepackage{amscd,amsthm,amssymb,amsfonts}
\usepackage{mathrsfs}
\usepackage{dsfont}
\usepackage{stmaryrd}
\usepackage{euscript}
\usepackage{expdlist}
\usepackage{enumerate}

\usepackage[all]{xy}
\usepackage[T1]{fontenc}

\theoremstyle{plain}
\newtheorem{thm}{Theorem}[section]
\newtheorem{thmA}{Theorem}

\newtheorem*{thm*}{Theorem}

\newtheorem{lm}[thm]{Lemma}
\newtheorem{cor}[thm]{Corollary}
\newtheorem*{cor*}{Corollary}
\newtheorem{prop}[thm]{Proposition}
\newtheorem*{conj*}{Conjecture}

\theoremstyle{remark}
\newtheorem*{remark}{Remark}
\newtheorem*{thank}{Acknowledgments}

\theoremstyle{definition}
\newtheorem*{defn*}{Definition}

\newtheorem{I_Remark*}{Remark}
\newtheorem{defn}[thm]{Definition}

\newcommand{\nc}{\newcommand}

\newcommand{\beq}{\begin{equation}}
\newcommand{\eeq}{\end{equation}}
\newcommand{\bpmx}{\begin{pmatrix}}
\newcommand{\epmx}{\end{pmatrix}}
\newcommand{\bbmx}{\begin{bmatrix}}
\newcommand{\ebmx}{\end{bmatrix}}
\newcommand{\wh}{\widehat}

\newcommand{\beqcd}[1]{\begin{equation*}\label{#1}\tag{#1}}
\newcommand{\eeqcd}{\end{equation*}}

\numberwithin{equation}{section}

\def\parref#1{\ref{#1}}
\def\thmref#1{Theorem~\parref{#1}}
\def\propref#1{Proposition~\parref{#1}}
\def\corref#1{Corollary~\parref{#1}}

\def\lmref#1{Lemma~\parref{#1}}

\def\defref#1{Definition~\parref{#1}}

\def\makeop#1{\expandafter\def\csname#1\endcsname
  {\mathop{\rm #1}\nolimits}\ignorespaces}

\makeop{Hom}   \makeop{End}   \makeop{Aut}   
\makeop{Pic} \makeop{Gal}       \makeop{Div} \makeop{Lie}
\makeop{PGL}   \makeop{Corr} \makeop{PSL} \makeop{sgn} \makeop{Spf}
 \makeop{Tr} \makeop{Nr} \makeop{Fr} \makeop{disc}
\makeop{Proj} \makeop{supp} \makeop{ker}   \makeop{Im} \makeop{dom}
\makeop{coker} \makeop{Stab} \makeop{SO} \makeop{SL} \makeop{SL}
\makeop{Cl}    \makeop{cond} \makeop{Br} \makeop{inv} \makeop{rank}
\makeop{id}    \makeop{Fil} \makeop{Frac}  \makeop{GL} \makeop{SU}
\makeop{Trd}   \makeop{Sp} \makeop{Tr}    \makeop{Trd} \makeop{Res}
\makeop{ind} \makeop{depth} \makeop{Tr} \makeop{st} \makeop{Ad}
\makeop{Int} \makeop{tr}    \makeop{Sym} \makeop{can} \makeop{SO}
\makeop{torsion} \makeop{GSp} \makeop{Tor}\makeop{Ker} \makeop{rec}
\makeop{Ind} \makeop{Coker}
 \makeop{vol} \makeop{Ext} \makeop{gr} \makeop{ad}
 \makeop{Gr}\makeop{corank} \makeop{Ann}
\makeop{Hol} 
\makeop{Fitt} \makeop{Mp} \makeop{CAP}

\def\ord{{ord}}

\def\Ord{{\mathrm{ord}}}

\DeclareMathOperator{\Eis}{Eis}

\DeclareMathAlphabet{\mathpzc}{OT1}{pzc}{m}{it}

\def\makebb#1{\expandafter\def
  \csname bb#1\endcsname{{\mathbb{#1}}}\ignorespaces}
\def\makebf#1{\expandafter\def\csname bf#1\endcsname{{\bf
      #1}}\ignorespaces}
\def\makegr#1{\expandafter\def
  \csname gr#1\endcsname{{\mathfrak{#1}}}\ignorespaces}
\def\makescr#1{\expandafter\def
  \csname scr#1\endcsname{{\EuScript{#1}}}\ignorespaces}
\def\makecal#1{\expandafter\def\csname cal#1\endcsname{{\mathcal
      #1}}\ignorespaces}

\def\doLetters#1{#1A #1B #1C #1D #1E #1F #1G #1H #1I #1J #1K #1L #1M
                 #1N #1O #1P #1Q #1R #1S #1T #1U #1V #1W #1X #1Y #1Z}
\def\doletters#1{#1a #1b #1c #1d #1e #1f #1g #1h #1i #1j #1k #1l #1m
                 #1n #1o #1p #1q #1r #1s #1t #1u #1v #1w #1x #1y #1z}
\doLetters\makebb   \doLetters\makecal  \doLetters\makebf
\doLetters\makescr
\doletters\makebf   \doLetters\makegr   \doletters\makegr

    \def\setminus{\smallsetminus}

\normalsize

\makeop{Ram} \makeop{Rep} \makeop{mass}

\makeop{Bl}
\def\abs#1{\left|#1\right|}

\def\Qp{\Q_p}

\def\rmT{{\mathrm T}}
\def\rmN{{\mathrm N}}

\newcommand{\Z}{\mathbf Z}
\newcommand{\Q}{\mathbf Q}
\newcommand{\R}{\mathbf R}
\newcommand{\A}{\mathbf A}    
\newcommand{\F}{\mathbb F}

\def\frakp{{\mathfrak p}}

\def\frakq{\mathfrak q}

\def\frakn{\mathfrak n}

\newcommand{\<}{\langle}   
\renewcommand{\>}{\rangle} 

\def\ol{\overline}  \nc{\opp}{\mathrm{opp}} \nc{\ul}{\underline}

\newcommand{\pair}[2]{\< #1, #2\>}

\def\XYmatrix{\xymatrix@M=8pt} 
\def\ncmd{\newcommand}
\ncmd{\xysubset}[1][r]{\ar@<-2.5pt>@{^(-}[#1]\ar@<2.5pt>@{_(-}[#1]}
\ncmd{\XYmatrixc}[1]{\vcenter{\XYmatrix{#1}}}
\ncmd{\xyto}[1][r]{\ar@{->}[#1]}
\ncmd{\xyinj}[1][r]{\ar@{^(->}[#1]}
\ncmd{\xysurj}[1][r]{\ar@{->>}[#1]}
\ncmd{\xyline}[1][r]{\ar@{-}[#1]}
\ncmd{\xydotsto}[1][r]{\ar@{.>}[#1]}
\ncmd{\xydots}[1][r]{\ar@{.}[#1]}
\ncmd{\xyleadsto}[1][r]{\ar@{~>}[#1]}
\ncmd{\xyeq}[1][r]{\ar@{=}[#1]} \ncmd{\xyequal}[1][r]{\ar@{=}[#1]}
\ncmd{\xyequals}[1][r]{\ar@{=}[#1]}
\ncmd{\xymapsto}[1][r]{l\ar@{|->}[#1]}\ncmd{\xyimplies}[1][r]{\ar@{=>}[#1]}
\ncmd{\xyiso}{\ar[r]_-{\sim}}
\def\injxy{\ar@{^(->}}

\newcommand{\seesaw}[4]{{#1}\ar@{-}[rd]\ar@{-}[d]&{#2}\ar@{-}[d]\\
{#3}\ar@{-}[ru]&{#4}}

\def\Abs{{|\!\cdot\!|}} 

\def\bksl{\backslash}

\renewcommand\pmod[1]{\,(\mbox{mod }{#1})}

\renewcommand\Re{\text{Re}\,}

\usepackage[hidelinks,bookmarks=false]{hyperref}
\address{ The Institute of Mathematical Sciences~\\ The Chinese University of Hong Kong ~ \\ Hong Kong ~ }
\email{pinchihung1111@gmail.com}

\hypersetup{
  pdftitle={On the non-vanishing mod ell of central L-values with anticyclotomic twists for Hilbert modular forms},
  pdfauthor={Pin-Chi Hung}
}
\begin{document}

\title[Anticyclotomic twists for Hilbert modular forms]{On the non-vanishing mod $\ell$ of central $L$-values with anticyclotomic twists for Hilbert modular forms}
\author{Pin-Chi Hung}
\date{December 13, 2026}

\begin{abstract}
Let $K/F$ be a CM quadratic extension of a totally real field, and let $f$ be
a Hilbert modular newform over $F$. Fix a finite-order anticyclotomic
character $\chi_t$ of $K$ and a prime $\mathfrak p$ of $F$ with $F_{\mathfrak
p}=\mathbb{Q}_p$. For a prime $\ell\ne p$, we prove under suitable hypotheses
that the normalized central $L$-values of $f$ over $K$ twisted by $\chi_t\nu$
are nonzero modulo $\ell$ for all but finitely many finite-order characters
$\nu$ of the anticyclotomic $\mathbb{Z}_p$-extension at $\mathfrak p$. At
split primes in the conductor of $\chi_t$ away from the level of $f$, we
compute the local toric integrals and relate character sums to depletion by
finite Fourier inversion. For ordinary forms of possibly non-parallel weight,
we construct anticyclotomic $p$-adic $L$-functions, prove an interpolation
formula at critical specializations, and give a criterion for the vanishing
of the Iwasawa $\mu$-invariant.
\end{abstract}
\maketitle

\tableofcontents

\section{Introduction}
Let $f$ be a Hilbert modular newform over a totally real field $F$
and let $K/F$ be a totally imaginary quadratic extension. We study
the central values of the base change of $f$ to $K$ twisted by
$\chi_t\nu$, where $\chi_t$ is fixed and $\nu$ varies in an
anticyclotomic tower. Our approach extends the construction of Chida
and Hsieh \cite{Hsieh_Chida} to Hilbert modular forms of possibly
non-parallel weight. Following Mazur, Tate and Teitelbaum
\cite{MTT:padicBSD}, we form theta elements by evaluating a quaternionic
newform at Gross points. Their squares interpolate the central values.

The choice of Gross points matters even at primes away from $p$.
At a split prime where $\chi_t$ is ramified, the average of a spherical
vector over the diagonal units vanishes. We translate the vector before
averaging. The same translate enters both the local period calculation
and the proof of non-vanishing in positive characteristic.

Put $d=[F:\Q]$.
Fix a CM-type $\Sigma$ of $K$. Namely, $\Sigma$ is a subset of $\Hom(K,\mathbf{C})$ such that
\[\Sigma\sqcup \overline{\Sigma}=\Hom(K,\mathbf{C});\ \Sigma\cap \overline{\Sigma}=\emptyset.\] Here the bar notation is used for the complex conjugation.
Then $\Sigma$ induces an identification $K\otimes_{\Q}\R \simeq \mathbf{C}^{\Sigma}$. We shall identify $\Sigma$ with the set of archimedean places of $F$ via the restriction. For each $k=\sum_{\sigma\in \Sigma}k_{\sigma}\sigma\in \Z[\Sigma]$, we write $\Gamma_{\Sigma}(k)=\prod_{\sigma\in \Sigma}\Gamma(k_{\sigma})$, and if $x=(x_{\sigma})\in (A^{\times})^{\Sigma}$ for an algebra $A$, we let $x^{k}:=\prod_{\sigma\in \Sigma}x_{\sigma}^{k_{\sigma}}$. Here $\Gamma$ stands for the classical Gamma function.

Let $f$ be a Hilbert modular newform of weight $k=\sum_{\sigma\in \Sigma}k_{\sigma}\sigma\in \Z[\Sigma]$ and level $\mathfrak{n}$ (an integral ideal of $F$) over $F$ with Hecke eigenvalues $\{a(\mathfrak{l},f)\}_{\mathfrak{l}\subset \mathcal{O}_{F}}$. If we fix a prime $\mathfrak{p}$ in $F$ lying above $p$, then $K$ determines a factorization
\[\mathfrak{n}=\mathfrak{p}^{n_{\mathfrak{p}}} \mathfrak{n}^{+}  \mathfrak{n}^{-}\ \ (\mathfrak{p},\mathfrak{n}^{+}\mathfrak{n}^{-})=1, \ n_{\mathfrak{p}}\leq 1,\]
where $\mathfrak{n}^{+}$ (resp. $\mathfrak{n}^{-}$) is only divisible by primes that are split (resp. inert or ramified) in $K$. We fix a finite-order \emph{branch} character \[\chi_{t}:K^{\times}\A_{F}^{\times}\bksl \A_{K}^{\times}\rightarrow \mathbf{C}^{\times}\] of conductor $\mathfrak{c}\cdot\mathcal{O}_{K}$ ($\mathfrak{c}\subset \mathcal{O}_{F}, (\mathfrak{c},\mathfrak{p})=1$) and assume that
\[\mathfrak{n}^{-}=\mathfrak{n}^{-}_{b}\mathfrak{n}^{-}_{c}\] such that
\begin{enumerate}
  \item $\mathfrak{n}^{-}$ is square-free;
  \item $(\mathfrak{c},\mathfrak{n}^{-}_{b})=1$ and the number of prime factors of $\mathfrak{n}^{-}_{b}$ has the same parity as $d$.
\end{enumerate}

Write $\mathfrak c=\mathfrak c^+\mathfrak c^-$ according as the prime
divisors split or do not split in $K$. As in \S4.1, we assume
$(\mathfrak c,\mathfrak n^+)=1$. Thus $\pi_v$ is unramified at every
$v\mid\mathfrak c^+$. We use the Gross points of \S3.1 at all such
places. The special value formula in \thmref{T:toricp} and the
interpolation formula in \propref{P:evaluationchi} include both parts
of the conductor.

Fix a decomposition $\mathfrak{n}^{+}\mathcal{O}_{K}=\mathfrak{N}^{+}\overline{\mathfrak{N}^{+}}$. For a finite place $v$ write $q_v=\rmN v$ and let $\epsilon_{v}(f)\in \{\pm1\}$ denote the local root number of $f$, so $\epsilon_{v}(f)=1$ if $v\nmid \mathfrak{n}$, and $\epsilon_{v}(f)$ is the eigenvalue of Atkin-Lehner involution at $v$ if $v\mid \mathfrak{n}$. For each place $v$ non-split in $K$, we fix a uniformizer $\varpi_{K_{v}}$ in $K_{v}$. We assume throughout that the local root numbers satisfy
\beqcd{ST}
\begin{aligned}
\epsilon_{v}(f)\cdot\chi_t(\varpi_{K_{v}})=-1&\text{ if }v\mid \mathfrak{n}^{-}_{b}\text{ is ramified in }K, \\
\text{$v$ is ramified and  }\epsilon_{v}(f)\cdot\chi_t(\varpi_{K_{v}})=1&\text{ if }v\mid \mathfrak{n}^{-}_{c}\text{ and }v\nmid \mathfrak{c}.
\end{aligned}
\eeqcd

For each $n\geq 1$, let $\mathcal{O}_{\mathfrak{p}^{n}\mathfrak{c}}:=\mathcal{O}_{F}+\mathfrak{p}^{n}\mathfrak{c}\cdot \mathcal{O}_{K}$ be the order of $K$ of conductor $\mathfrak{p}^{n}\mathfrak{c}$. Let $K_n$ be the relative ring class field corresponding to $G_n$ in \S5.2 and $\mathcal{G}_{\mathfrak{p}^{n}\mathfrak{c}}=\Gal(K_{n}/K)$ be its Galois group. Let $\mathcal{G}_{\infty}:=\varprojlim_{n} \mathcal{G}_{\mathfrak{p}^{n}\mathfrak{c}}$ and let $\Gamma^{-}$ be its maximal $\Z_{p}$-free quotient. Denote by $rec_{K}:\A_{K}^{\times}\rightarrow G_{K}^{ab}$ the geometrically normalized reciprocity law. Fix an embedding $\iota_{\infty}:\overline{\Q}\hookrightarrow \mathbf{C}$ and an isomorphism $\iota:\mathbf{C}\simeq \mathbf{C}_{p}$.
To each locally algebraic $p$-adic character $\wh{\nu}:\Gamma^{-}\rightarrow \mathbf{C}_{p}^{\times}$ of weight $(m,-m)$ ($m=\sum_{\sigma\in \Sigma}m_{\sigma}\sigma\in Z[\Sigma]$), we can associate a Hecke character $\nu:K^{\times}\bksl \A_{K}^{\times}\rightarrow \mathbf{C}^{\times}$ of weight $(m,-m)$ defined by
\[\nu(a):=\iota^{-1}(\wh{\nu}(rec_{K}(a))(\overline{a_{p}}/a_{p})^{m})(a_{\infty}/\overline{a_{\infty}})^{m},\]
where $a_{p}\in (K\otimes_{\Q}\Q_{p})^{\times}$ and $a_{\infty}\in (K\otimes_{\Q}\R)^{\times}$ are the $p$-component and $\infty$-component of $a$. We call $\wh{\nu}$ the \emph{$p$-adic avatar} of $\nu$. Let $\mathfrak{X}_{p}^{crit}$ be the set of \emph{critical specializations} consisting of locally algebraic $p$-adic
characters $\wh{\nu}:\Gamma^{-}\rightarrow \mathbf{C}_{p}^{\times}$ of weight $(m,-m)$ with
\[-k_{\sigma}/2< m_{\sigma}< k_{\sigma}/2, \hbox{ for all } \sigma\in \Sigma. \]

Put $k_{mx}=\max_\sigma k_\sigma$. If $\mathfrak p\nmid\mathfrak n$,
choose a root $A_{\mathfrak p}$ of
$X^2-a(\mathfrak p,f)X+(\rmN\mathfrak p)^{k_{mx}-1}$.
If $\mathfrak p\mid\mathfrak n$, put $A_{\mathfrak p}=a(\mathfrak p,f)$.
In either case put
$\alpha_{\mathfrak p}=A_{\mathfrak p}(\rmN\mathfrak p)^{(2-k_{mx})/2}$.
Let $\mathcal{O}_{f}$  be the ring of integers of the Hecke field of $f$. Fix a prime $\lambda$ of $\overline{\Q}$ and let $\mathcal{O}_{f,\lambda}$ be the completion of $\mathcal{O}_{f}$ with respect to $\lambda$. Let $\mathcal{O}_{f,\lambda}[\chi_{t}]$ be the extension of $\mathcal{O}_{f,\lambda}$ by adjoining the values of $\chi_{t}$.
Suppose $\lambda$ has residue characteristic $p$. Our first theorem is the construction of the anticyclotomic $p$-adic $L$-function attached to $f$ with the explicit evaluation formula at critical specializations. For an algebraic extension of number fields $E/F$, we let $D_{E/F}$ (resp. $D_{E}$) be the relative discriminant (resp. absolute discriminant) of $E/F$.

\begin{thmA}\label{T:main1}Assume \eqref{ST}. Suppose further that
\begin{enumerate}
  \item $p>k_{\sigma}-2$ for all $\sigma\in \Sigma$,
  \item the ordinary condition \eqref{ord} holds.
\end{enumerate}
Then there is a theta element
$\Theta_\infty\in\mathcal O[[\Gamma^-]]$ with the integral normalization of \S5.3, where $\mathcal O$ is a sufficiently large coefficient ring over $\mathcal O_{f,\lambda}[\chi_t]$.
For $\widehat\nu\in\mathfrak X_p^{crit}$ of weight $(m,-m)$ and
conductor $\mathfrak p^s$, put $\chi=\chi_t\nu$. Then
\begin{align*}
 \widehat\nu(\Theta_\infty^2)
 &=\Gamma_\Sigma(k/2+m)\Gamma_\Sigma(k/2-m)
 \frac{L(f/K,\chi,k_{mx}/2)}{\Omega_{\pi,\mathfrak n_b^-}^{(p)}}\\
 &\quad{}\cdot C_{R,m}\,\chi(\mathfrak N^+)\,\xi_J(\chi)
 \,\rmN(\mathfrak c^+)\rmN(\mathfrak c^-)
 \prod_{v\mid\mathfrak p\mathfrak n_c^-}\epsilon_v(f)\\
 &\quad{}\cdot\alpha_{\mathfrak p}^{-2s}(\rmN\mathfrak p)^s
 e_{\mathfrak p}(f,\chi)^{2-\ord_{\mathfrak p}\mathfrak n}.
\end{align*}
Here $C_{R,m}$ is the constant in \eqref{eq:CM-constant},
$\xi_J(\chi)$ is the unramified factor in \eqref{eq:Jphase}, and $e_{\mathfrak{p}}(f,\chi_{t}\nu)$ is the $\mathfrak{p}$-adic multiplier given by
\begingroup\small
\[e_{\mathfrak{p}}(f,\chi_{t}\nu)=\begin{cases}
1 & \hbox{if $\chi_{\mathfrak p}$ is ramified;}\\
(1-\alpha_{\mathfrak{p}}^{-1}\chi_{t}\nu(\mathfrak{P}))(1-\alpha_{\mathfrak{p}}^{-1}\chi_{t}\nu(\overline{\mathfrak{P}})) & \hbox{if $s=0$ and $\mathfrak{p}=\mathfrak{P\overline{P}}$ is split;}\\
1-\alpha_{\mathfrak{p}}^{-2} & \hbox{if $s=0$ and $\mathfrak{p}$ is inert;}\\
1-\alpha_{\mathfrak{p}}^{-1}\chi_{t}\nu(\mathfrak{P}) & \hbox{if $s=0$\hbox{ and }$\mathfrak{p}=\mathfrak{P}^{2}$ is ramified.}
\end{cases}
\]
\endgroup

\end{thmA}
\begin{remark}
\begin{enumerate}
  \item The precise definition of $L(f/K,\chi_{t}\nu,s)$ will be recalled in \S 2.3 and \S 5.2. $L(f/K,\chi_{t}\nu,s)$ can be defined via classical Dirichlet series and satisfies a functional equation that relates $s$ and $k_{mx}-s$.
  \item The period $\Omega_{\pi,\mathfrak n_b^-}$ in \eqref{eq:period}
and its integral normalization $\Omega_{\pi,\mathfrak n_b^-}^{(p)}$
in \eqref{eq:p-period} are independent of $\nu$.

\item Chida and Hsieh \cite{Hsieh_Chida} consider characters of $p$-power conductor. The fixed tame conductor $\mathfrak c$ contributes the factor $\rmN\mathfrak c$ in the interpolation formula.
\end{enumerate}
\end{remark}

Our second theorem generalizes \cite[Theorem 5.7]{Hsieh_Chida} on the vanishing of
the Iwasawa $\mu$-invariant of the theta element to the case of Hilbert modular forms.

\begin{thmA}\label{T:main2}Let $\rho_{f,\lambda}:\Gal(\overline{F}/F)\rightarrow \GL_{2}(\mathcal{O}_{f,\lambda})$
be the Galois representation associated to $f$. In addition to the assumptions in \thmref{T:main1}, suppose further that
\begin{enumerate}
  \item the scalar function in \eqref{eq:nonvamu1} is nonzero modulo $\lambda$,
  \item $p\nmid 2\rmN\mathfrak c$ and $p\nmid(\rmN\frakq+1)$ for $\frakq\mid \mathfrak c^-$,
  \item the residual representation $\overline{\rho}_{\pi,\lambda}|_{\Gal(\ol{F}/K)}$ is absolutely irreducible.
\end{enumerate}
Then the Iwasawa $\mu$-invariant of $\Theta_{\infty}$ vanishes.
\end{thmA}

\begin{remark}
The scalar condition concerns the integral weight representation at
$p$. As explained after \thmref{T:nonvanmodp}, it follows from
ordinarity and normalization if every $v\mid p$ other than
$\mathfrak p$ is unramified over $\Q_p$ and prime to the level.
In particular this suffices when $\mathfrak p$ is the only place
above $p$. The condition is independent of the split calculation
at $v\mid\mathfrak c^+$.

\end{remark}

Now, suppose that $\lambda$ has residue characteristic $\ell\neq p$ and consider the problem of non-vanishing modulo $\lambda$ of central $L$-values with anticyclotomic twists. We obtain the following result, which is a generalization of \cite[Theorem 5.9]{Hsieh_Chida}.

\begin{thmA} \label{T:main3}
Assume \eqref{ST}. Let $\ell\ne p$ be a rational prime such that
\begin{enumerate}
  \item $[F_{\frakp}:\Qp]=1$,
  \item $\ell\nmid 2\rmN(\mathfrak n\mathfrak c)D_K$, $\ell>k_{\sigma}-2$ for all $\sigma\in \Sigma$,
  \item $\ell\nmid(\rmN\frakq+1)$ for all $\frakq\mid \mathfrak c^-$,
  \item $\overline{\rho}_{f,\lambda}|_{\Gal(\ol{F}/K)}$ is absolutely irreducible.
\end{enumerate}
Then for all but finitely many $\nu:\Gamma^{-}\rightarrow \mu_{p^{\infty}}$, we have
\[\frac{L(f/K,\chi_{t}\nu,\frac{k_{mx}}{2})}{\Omega_{\pi,\mathfrak{n}^{-}_{b}}}\not\equiv 0\pmod{\lambda}.\]
\end{thmA}

The split part of the conductor imposes no congruence condition on
$q_v=\rmN v$ modulo $\ell$ beyond $\ell\nmid q_v$. In
\lmref{P:split-integral}, the index of the local order occurs in the
denominator of the toric integral. This index cancels against the
volume of the order when we pass to the theta sum. In
\lmref{L:split-average}, we work directly with the finite sum. Composing
it with the inverse character sum recovers the depleted vector up to a
unit. This argument also applies when the character loses conductor
upon reduction.

Sections~2 and~3 introduce the local conventions, quaternionic modular
forms and Gross points. Section~4 evaluates the toric periods by
Waldspurger's formula. Section~5 passes from periods to theta elements,
and \S6 proves the non-vanishing statements using the distribution
of CM points due to Cornut and Vatsal \cite{Vatsal_Cornut:Documenta}.

\begin{thank}
The author was partially supported by MOST grant 103-2115-M-002-012-MY5. The author thanks the referees for their comments and suggestions and
Ming-Lun Hsieh for suggesting the use of depletion at split primes.
\end{thank}

\section{Notation and definitions}
\subsection{Notation}
If $L$ is a number field, $\mathcal{O}_{L}$ is the ring of integers of $L$, $\A_{L}$ is the adele of $L$ and $\A_{L,f}$ is the finite part of $\A_{L}$. Let $\A= \A_{\Q}$. Let $\psi=\prod \psi_{q}$ be the standard additive character of $\A/ \Q$ such that $\psi(x_{\infty})=\exp(2\pi i x_{\infty})$, $x_{\infty}\in \R$.

We fix once and for all an embedding $\iota_{\infty}:\bar{\Q}\hookrightarrow \mathbf{C}$ and an isomorphism $\iota:\mathbf{C} \simeq \mathbf{C}_{q}$ for each rational prime $q$, where $\mathbf{C}_{q}$ is the completion of an algebraic closure of $\Q_{q}$. Let $\iota_{q}=\iota \iota_{\infty}:\bar{\Q}\hookrightarrow \mathbf{C}_{q}$ be their composition. Let $\Ord_{q}:\mathbf{C}_{q}\rightarrow \Q\cup \{\infty\}$ be the $q$-adic valuation on $\mathbf{C}_{q}$ normalized so that $\Ord_{q}(q)=1$. We regard $L$ as a subfield in $\mathbf{C}$ (resp. $\mathbf{C}_{q}$) via $\iota_{\infty}$ (resp. $\iota_{q}$) and $\Hom(L,\bar{\Q})=\Hom(L,\mathbf{C}_{q})$.

Let $\bar{\Z}$ be the ring of algebraic integers of $\bar{\Q}$ and let $\bar{\Z}_{q}$ be the $q$-adic completion of $\bar{\Z}$ in $\mathbf{C}_{q}$. Denote by $\widehat{\Z}$ the finite completion of $\Z$. For an abelian group $M$, let $\widehat{M}:=M\otimes_{\Z}\widehat{\Z}$.

\subsection{Measures on local fields.}
Let $\Abs_{\Q_q}$ be the standard absolute value on $\Q_q$ and let $F$ be a finite extension of $\Q_q$. If $F$ is non-archimedean, we denote by $\mathcal{O}_{F}$ the ring of integers of $F$. Denote by $\varpi_{F}$ a uniformizer of $F$. For an extension $E/F$ of local fields over $\Q_{q}$, let $D_{E/F}$ (resp. $\mathcal{D}_{E/F}$) be the discriminant (resp. different) of $E/F$ and let $D_{F}$ (resp. $\mathcal{D}_{F}$) be the absolute discriminant (resp. different) of $F$. Let $\Abs_{F}$ be the absolute value of $F$ normalized by $\abs{x}=\abs{N_{F/ \Q_{q}}(x)}_{\Q_{q}}$. We often simply write $\abs{x}=\abs{x}_{F}$ for $x\in F$ if it is clear from the context without possible confusion. Let $\psi_{F}:=\psi_{q}\circ \Tr_{F/ \Q_{q}}$, where $\Tr_{F/ \Q_{q}}$ is the trace map from $F$ to $\Q_{q}$.

Let $dx$ be the Haar measure on $F$ self-dual with respect to the pairing $(x,x')\mapsto \psi_{F}(xx')$. If $F$ is non-archimedean, then $\vol(\mathcal{O}_{F},dx)= \abs{D_{F}}_{\Q_{q}}^{\frac{1}{2}}$. We recall the definition of the local zeta function $\zeta_{F}(s)$. If $F$ is non-archimedean, then \[\zeta_{F}(s)=\frac{1}{1-\abs{\varpi_{F}}_{F}^{s}},\] where $\varpi_{F}$ is a uniformizer of $F$.
If $F$ is archimedean, then
\[\zeta_{\R}(s)=\Gamma_{\R}(s):=\pi^{-\frac{s}{2}}\Gamma(\frac{s}{2});\hbox{ }\zeta_{\mathbf{C}}(s)=\Gamma_{\mathbf{C}}(s):=2(2\pi)^{-s}\Gamma(s). \] The Haar measure $d^{\times}x$ in $F^{\times}$ is normalized by \[d^{\times}x=\zeta_{F}(1)\frac{dx}{\abs{x}}.\] In particular, if $F=\R$, then $dx$ is the Lebesgue measure and $d^{\times}x=\abs{x}_{\R}^{-1}dx$, and if $F=\mathbf{C}$, then $dx$ is twice the Lebesgue measure on $\mathbf{C}$ and $d^{\times}x=2\pi^{-1}r^{-1}drd\theta$ ($x=re^{i\theta}$).

\subsection{$L$-functions.}
Let $F$ be a non-archimedean local field. Let $\pi$ be an irreducible admissible representation of $\GL_{2}(F)$. Let $L(s,\pi)$ and $\epsilon(s,\pi,\psi_{F})$ be the associated local $L$-function and local epsilon factor respectively \cite[Theorem 2.18(iv)]{Jacquet_Langlands:GLtwo}.

Let $K$ be a quadratic extension of $F$. We write $\pi_{K}$ for the base change of $\pi$. Let $\mu,\nu:F^{\times}\rightarrow \mathbf{C}^{\times}$ be two characters of $F^{\times}$. Suppose that either
$\pi=\pi(\mu,\nu)$ is a principal series if $\mu\nu^{-1}\neq \Abs^{\pm}$ or $\pi=\sigma(\mu,\nu)$ is a special representation if $\mu\nu^{-1}= \Abs$. Let $\chi:K^{\times}\rightarrow \mathbf{C}^{\times}$ be a character. We recall the definition of local $L$-functions $L(s,\pi_{K}\otimes\chi)$ \cite[\S 20]{Jacquet:GLtwoPartII}.
If $K=F\oplus F$, then we write $\chi=(\chi_{1},\chi_{2}):F^{\times}\oplus F^{\times}\rightarrow \mathbf{C}^{\times}$ and put \[L(s,\pi_{K}\otimes\chi)=\begin{cases}
L(s,\pi\otimes\chi_{1})L(s,\pi\otimes\chi_{2}) & \hbox{if $\mu\nu^{-1}\neq \Abs^{\pm}$,}\\
L(s,\mu\chi_{1})L(s,\mu\chi_{2}) & \hbox{if $\mu\nu^{-1}=\Abs$.}
\end{cases}\]
If $K$ is a field, then
\[L(s,\pi_{K}\otimes\chi)=\begin{cases}
L(s,\mu'\chi)L(s,\nu'\chi) & \hbox{if $\mu\nu^{-1}\neq \Abs^{\pm}$,}\\
L(s,\mu'\chi) & \hbox{if $\mu\nu^{-1}=\Abs$.}
\end{cases}\]
Here $\mu'=\mu\circ \rmN_{K/F}$, $\nu'=\nu\circ \rmN_{K/F}$ are characters of $K^{\times}$.

\subsection{Whittaker and Kirillov models.}
Let $F$ be a number field and let $v$ be a place of $F$. Let $\pi$ be an irreducible admissible representation of $\GL_{2}(F_{v})$. We denote by $\mathcal{W}(\pi,\psi_{v})$ the Whittaker model of $\pi$ attached to the additive character $\psi_{v}=\psi_{F_{v}}:F_{v}\rightarrow \mathbf{C}^{\times}$ \cite[Chapter1, \S 2, page60]{Jacquet_Langlands:GLtwo}. Recall that $\mathcal{W}(\pi,\psi_{v})$ is a subspace of the space of smooth functions $W:\GL_{2}(F_{v})\rightarrow \mathbf{C}$ such that
\begin{enumerate}
\item $W(\left(
          \begin{array}{cc}
            1 & x \\
            0 & 1 \\
          \end{array}
        \right)
g)=\psi_{v}(x)W(g)$ for all $x\in F_{v}$.
\item If $v$ is archimedean, $W(\left(
          \begin{array}{cc}
            a & 0 \\
            0 & 1 \\
          \end{array}
        \right))=O(\abs{a}^{M})$ for some positive number $M$.
\end{enumerate}
Let $\mathcal{K}(\pi,\psi_{v})$ be the Kirillov model of $\pi$. If $F_{v}$ is non-archimedean, then $\mathcal{K}(\pi,\psi_{v})$ is a subspace of smooth $\mathbf{C}$-valued functions on $F_{v}^{\times}$, containing all Bruhat-Schwartz functions on $F_{v}^{\times}$. In addition, it is well known that we have the following
$\GL_{2}(F_{v})$-equivariant isomorphism
\begin{align*}
\mathcal{W}(\pi,\psi_{v}) &\longrightarrow  \mathcal{K}(\pi,\psi_{v})\\
W & \longmapsto \xi_{W}(a):=W(\left(
                               \begin{array}{cc}
                                 a & 0 \\
                                 0 & 1 \\
                               \end{array}
                             \right)).
\end{align*}
If $F_{v}$ is non-archimedean and $\mathfrak{n}$ is an integral ideal in $\mathcal{O}_{F_{v}}$, we put
\[U_{0}(\mathfrak{n})=\left \{g=\left(
                                           \begin{array}{cc}
                                             a & b \\
                                             c & d \\
                                           \end{array}
                                         \right)\in \GL_{2}(\mathcal{O}_{F_{v}})\bigg\vert c\in \mathfrak{n}
\right \}.
\] Let $\frakn$ be the conductor of $\pi$. Let $W_{\pi}$ be the normalized Whittaker newform characterized by $W_{\pi}(d_{F_{v}})=1$ and $W_{\pi}(gu)=W_{\pi}(g)$ for all $u\in U_{0}(\mathfrak{n})$. Here $d_{F_{v}}$ is a generator of $\mathcal{D}_{F_{v}}$.
If $F_{v}=\R$ and $\pi$ is a discrete series of weight $k$, then the normalized Whittaker newform $W_{\pi}\in \mathcal{W}(\pi,\psi_{v})$ is defined by
\begin{align*}
W_{\pi}(z\left(
             \begin{array}{cc}
               a & x \\
               0 & 1 \\
             \end{array}
           \right)\left(
                    \begin{array}{cc}
                      \cos\phi & \sin\phi \\
                      -\sin\phi & \cos\phi \\
                    \end{array}
                  \right)
)=& a^{\frac{k}{2}}e^{-2\pi a}\mathbb{I}_{\R_{+}}(a)\cdot \sgn(z)^{k}\psi(x)e^{ik\phi}\\
& (a,z\in \R^{\times},x,\theta\in \R).
\end{align*}

The zeta integral $\Psi(s,W,\chi)$ for $W\in \mathcal{W}(\pi,\psi_{v})$ and a character $\chi:F_{v}^{\times}\rightarrow \mathbf{C}^{\times}$ is defined by
\[\Psi(s,W,\chi)=\int_{F_{v}^{\times}}W(\left(
                                                     \begin{array}{cc}
                                                       a & 0 \\
                                                       0 & 1 \\
                                                     \end{array}
                                                   \right)
)\chi(a)\abs{a}^{s-\frac{1}{2}}d^{\times}a\ \ (s\in\mathbf{C}).\]
Then $\Psi(s,W,\chi)$ converges absolutely for $\Re s\gg 0$ and has meromorphic continuation to the whole $s\in \mathbf{C}$. If $\chi_{\mathfrak p}$ is unramified, then
\begin{equation}\label{eq:zetaintegral}
\Psi(s,W_{\pi},\chi)=L(s,\pi\otimes \chi)\cdot \rmN\mathcal{D}_{F}^{-\frac{1}{2}}.
\end{equation}

\begin{remark}
For the conventions and results in this subsection see \cite{Jacquet_Langlands:GLtwo}.
\end{remark}

\section{Gross points and modular forms on definite quaternion algebras}
Denote by $z\mapsto \overline{z}$ the nontrivial element in $\Gal(K/F)$.
Fix a prime $\ell\nmid\rmN(\mathfrak n_b^-)$, possibly equal to $p$. We choose $\theta\in K$ such that
\begin{enumerate}
  \item $\Im(\sigma(\theta))>0$ for all $\sigma\in \Sigma$,
  \item $\{1,d_{F_{v}}^{-1}\theta\}$ is an $\mathcal{O}_{F_{v}}$-basis of $\mathcal{O}_{K_{v}}$ for all $v\mid D_Kp\ell\mathfrak c\mathfrak n$,
  \item $d_{F_{v}}^{-1}\theta$ is a uniformizer of $K_{v}$ for every $v$ ramified in $K$.
\end{enumerate}
Then $\theta$ is a generator of $K/F$ and we put $\delta=\theta-\overline{\theta}\in K^{\times}$.
Let $B$ be the definite quaternion algebra over $F$ which is ramified precisely at the prime factors of $\mathfrak{n}^{-}_{b}$ and all the archimedean places $\sigma\in \Sigma$. We can regard $K$ as a subalgebra of $B$. Write $\rmT$ and $\rmN$ for the reduced trace and norm of $B$ respectively. Let $G=B^{\times}$ be the algebraic group over $F$ and $Z=F^{\times}$ be the center of $G$. We choose a basis of $B=K\oplus K\cdot J$ over $K$ such that
\begin{itemize}
  \item $J^{2}=\beta\in F^{\times}$ with $\sigma(\beta)<0$ for all $\sigma\in \Sigma$ and $Jt=\overline{t}J$ for all $t\in K$.
  \item $\beta\in (\mathcal{O}_{F_{v}}^{\times})^{2}$ for all $v\mid p\ell\mathfrak c\mathfrak n^+\mathfrak n_c^-$ and $\beta\in \mathcal{O}_{F_{v}}^{\times}$ for all $v\mid D_{K}$.
\end{itemize}
Put $\theta_v=d_{F_v}^{-1}\theta$ and, at split places under consideration, write $\vartheta$ for its component at $w$. Fix a square root $\sqrt{\beta}\in \overline{\Q}$ of $\beta$. For each $v\mid p\ell\mathfrak c\mathfrak n^+\mathfrak n_c^-$, we define the isomorphism $i_{v}:B_{v}:=B\otimes_{F}F_{v}\simeq M_{2}(F_{v})$ by
\begin{equation}\label{eq:BtoM2local}
i_{v}(\theta_{v})=\left(
                     \begin{array}{cc}
                       \rmT(\theta_{v}) & -\rmN(\theta_{v}) \\
                       1 & 0 \\
                     \end{array}
                   \right); \ i_{v}(J)=\sqrt{\beta}\left(
                                                     \begin{array}{cc}
                                                       -1 & \rmT(\theta_{v}) \\
                                                       0 & 1 \\
                                                     \end{array}
                                                   \right).
\end{equation}
For each finite place $v\nmid p\ell\mathfrak c\mathfrak n$, we fix an isomorphism $i_{v}:B_{v}\simeq M_{2}(F_{v})$ such that
\[i_{v}(\mathcal{O}_{K}\otimes \mathcal{O}_{F_{v}})\subset M_{2}(\mathcal{O}_{F_{v}}).\]
Finally, for $\sigma\in \Sigma$, we define
\[i_{\sigma}:B  \hookrightarrow M_{2}(\mathbf{C})\] by

\begin{equation}\label{eq:BtoM2}
a+bJ  \mapsto i_{\sigma}(a+bJ):=\left(
                                   \begin{array}{cc}
                                     \sigma(a) & \sigma(b\beta) \\
                                     \sigma(\overline{b}) & \sigma(\overline{a}) \\
                                   \end{array}
                                 \right) \ (a,b\in K).
\end{equation}

\subsection{Optimal embeddings and Gross points.}
Recall that we fixed a decomposition $\mathfrak{n}^{+}\mathcal{O}_{K}=\mathfrak{N}^{+}\overline{\mathfrak{N}^{+}}$. For each place $v\neq \mathfrak{p}$, we define $\varsigma_{v}\in G(F_{v})$ as follows:
\begin{align*}
\varsigma_{v}&=1 \quad\text{if }v\nmid\mathfrak p\mathfrak c\mathfrak n^+\mathfrak n_c^-,\\
\varsigma_v&=\begin{pmatrix}0&1\\-1&0\end{pmatrix}
 \quad\text{if }v\mid\mathfrak n_c^-,\ v\nmid\mathfrak c,\\
\varsigma_{v}&=\left(
                        \begin{array}{cc}
                          \vartheta & \overline{\vartheta} \\
                          1 & 1 \\
                        \end{array}
                      \right)\in \GL_{2}(K_{w})=\GL_{2}(F_{v}) \hbox{ if } v=w\overline{w} \hbox{ is split with } w\mid \mathfrak{N}^{+}.
\end{align*}
For $g\in B$, we put \[\iota_{\varsigma_{v}}(g):=i_{v}^{-1}(\varsigma_{v}^{-1}i_{v}(g)\varsigma_{v}).\]
If $v\mid \mathfrak{n}^{+}$ and $t=(t_{1},t_{2})\in K_{v}=K\otimes_{F}F_{v}=K_{w}\oplus K_{\overline{w}}$, then \[\iota_{\varsigma_{v}}(t)=\left(
                         \begin{array}{cc}
                           t_{1} & 0 \\
                           0 & t_{2} \\
                         \end{array}
                       \right).
\]
For each $v\mid \mathfrak{c}$, we write $\mathfrak{c}=(\varpi_{v})^{c_{v}}$ in $\mathcal{O}_{F_{v}}$, where $\varpi_{v}$ is a uniformizer in $\mathcal{O}_{F_{v}}$. At a non-split divisor of $\mathfrak c$ take $i_v$ in the basis
giving the companion matrix for $\theta_v$ in \eqref{eq:BtoM2local}.
For such a place put $r_{v}:= c_{v}- \Ord_{v}\mathfrak{n}=c_{v}-\Ord_{v}\mathfrak{n}^{-}_{c}\geq 0$ and let
\[\varsigma_{v}=\left(
             \begin{array}{cc}
               \varpi_{v}^{-r_{v}} & 0 \\
               0 & 1 \\
             \end{array}
           \right).\]

Suppose now that $v=w\bar w$ divides $\mathfrak c^+$. Write
$\mathcal O=\mathcal O_{F_v}$, $\varpi=\varpi_v$, $c=c_v$ and put
\[
 d(a)=\begin{pmatrix}a&0\\0&1\end{pmatrix},\quad
 n(x)=\begin{pmatrix}1&x\\0&1\end{pmatrix},\quad
 j=\begin{pmatrix}0&1\\1&0\end{pmatrix}.
\]
The square-unit condition on $\beta$ in \S3 can be imposed
simultaneously at the prescribed split and non-split places.
Indeed $B_v$ is split there, so $\beta$ is a local norm from $K_v$.
Replacing $J$ by $bJ$ multiplies $\beta$ by $\rmN_{K/F}(b)$.
Weak approximation in $K^\times$ gives the required local square
classes and valuations.

Choose $s_v$ so that
\[
 s_v^{-1}i_v(t)s_v=\operatorname{diag}(t_w,t_{\bar w}),\qquad
 s_v^{-1}i_v(J)s_v=\sqrt\beta\,j .
\]
For example, take a nonzero vector $e$ on the $w$-eigenline and use
$e$ and $\beta^{-1/2}i_v(J)e$ as the columns of $s_v$. Set
\begin{equation}\label{eq:split-Gross-point}
 g_c=d(\varpi^c)n(\varpi^{-c})
     =\begin{pmatrix}\varpi^c&1\\0&1\end{pmatrix},
 \qquad \varsigma_v=s_vg_c .
\end{equation}
The diagonal factor in $g_c$ fixes the normalization of the toric
period. It drops out when we conjugate the torus, since
\begin{equation}\label{eq:split-conjugation}
 g_c^{-1}\begin{pmatrix}a&0\\0&b\end{pmatrix}g_c
 =\begin{pmatrix}a&(a-b)\varpi^{-c}\\0&b\end{pmatrix}.
\end{equation}
This matrix is integral precisely when $a,b\in\mathcal O$ and
$a\equiv b\bmod\varpi^c$. The resulting order is
$\mathcal O+\varpi^c\mathcal O_{K_v}$, and the ratio $a/b$ identifies
the quotient of the two unit groups with
$(\mathcal O/\varpi^c\mathcal O)^\times$.

For each non-negative integer $n$, let $\varpi_{\mathfrak{p}}$ be a uniformizer of $\mathcal{O}_{F_{\mathfrak{p}}}$. We choose $\varsigma_{\mathfrak{p}}^{(n)}\in G(F_{\mathfrak{p}})$ as follows:
If $\mathfrak{p}=\mathfrak{P}\overline{\mathfrak{P}}$ splits in $K$, we put
\[\varsigma_{\mathfrak{p}}^{(n)}=\left(
                               \begin{array}{cc}
                                 \vartheta & -1 \\
                                 1 & 0 \\
                               \end{array}
                             \right)\left(
                                      \begin{array}{cc}
                                        \varpi_{\mathfrak{p}}^{n} & 0 \\
                                        0 & 1 \\
                                      \end{array}
                                    \right)\in \GL_{2}(K_{\mathfrak{P}})=\GL_{2}(F_{\mathfrak{p}}).
\]
If $\mathfrak{p}$ is inert or ramified in $K$, then we put
\[\varsigma_{\mathfrak{p}}^{(n)}=\left(
                               \begin{array}{cc}
                                 0 & 1 \\
                                 -1 & 0 \\
                               \end{array}
                             \right)\left(
                                      \begin{array}{cc}
                                        \varpi_{\mathfrak{p}}^{n} & 0 \\
                                        0 & 1 \\
                                      \end{array}
                                    \right).\]
Define $x_{n}:\A_{K}^{\times}\rightarrow G(\A)$ by
\[x_{n}(a):=a\cdot \varsigma^{(n)}\ \ (\varsigma^{(n)}=\varsigma_{\mathfrak{p}}^{(n)}\prod_{v\neq \mathfrak{p}}\varsigma_{v}).\]
We call the $x_n(a)$ the Gross points of conductor $\mathfrak p^n\mathfrak c$ associated to $K$.

Let $\mathcal{O}_{\mathfrak{p}^{n}\mathfrak{c}}=\mathcal{O}_{F}+\mathfrak{p}^{n}\mathfrak{c}\mathcal{O}_{K}$ be the order of $K$ of conductor $\mathfrak{p}^{n}\mathfrak{c}$. For each integral ideal $\mathfrak{m}$ prime to $\mathfrak{n}^{-}_{b}$, we denote by $R_{\mathfrak{m}}$ the Eichler order of level $\mathfrak{m}$ with respect to the isomorphisms $\{i_{v}:B_{v}\simeq M_{2}(F_{v})\}_{v\nmid \mathfrak{n}^{-}_{b}}$. For $\mathfrak m=\mathfrak n_B=\mathfrak n/\mathfrak n_b^-$, the local descriptions show that the inclusion $K\hookrightarrow B$ is an optimal embedding of $\mathcal{O}_{\mathfrak{p}^{n}\mathfrak{c}}$ into the Eichler order $B\cap \varsigma^{(n)}\wh{R}_{\mathfrak{m}}(\varsigma^{(n)})^{-1}$. In other words,
\begin{equation}\label{eq:optimal}
(B\cap\varsigma^{(n)}\wh{R}_{\mathfrak{m}}(\varsigma^{(n)})^{-1})\cap K= \mathcal{O}_{\mathfrak{p}^{n}\mathfrak{c}}.
\end{equation}

\subsection{Modular forms on definite quaternion algebras}
Let $h\geq 2$ be an even integer. For a ring $A$, we denote by $L_{h-2}(A)=\Sym^{h-2}(A^{2})$ the set of homogeneous polynomials of degree $h-2$ with coefficients in $A$. We write
\[L_{h-2}(A)=\bigoplus_{-\frac{h}{2}<m<\frac{h}{2}} A\cdot \mathbf{v}_{m} \ \ (\mathbf{v}_{m}:=X^{\frac{h-2}{2}-m}Y^{\frac{h-2}{2}+m}).\]
We let $\rho_{h}:\GL_{2}(A)\rightarrow \Aut_{A}L_{h-2}(A)$ be the unitary representation defined by
\[\rho_{h}(g)P(X,Y)=\det(g)^{-\frac{h-2}{2}}\cdot P((X,Y)g) \ \ (P(X,Y)\in L_{h-2}(A)).\]
If $A$ is a $\Z_{(p)}$-algebra with $p>h-2$, we define a pairing $\pair{}{}_{h-2}:L_{h-2}\times L_{h-2}\rightarrow A$ by
\[\pair{\sum_{i}a_{i}\mathbf{v}_{i}}{\sum_{j}b_{j}\mathbf{v}_{j}}=\sum_{-\frac{h}{2}<m<\frac{h}{2}}a_{m}b_{-m}\cdot (-1)^{\frac{h-2}{2}+m}\frac{\Gamma(\frac{h}{2}+m)\Gamma(\frac{h}{2}-m)}{\Gamma(h-1)}.\]
The pairing is $\GL_{2}(A)$-equivariant, i.e. For $P,P'\in L_{h-2}(A)$, we have
\[\pair{\rho_{h}(g)P}{\rho_{h}(g)P'}_{h-2}=\pair{P}{P'}_{h-2}.\]

Let $k=\sum_{\sigma}k_{\sigma}\sigma\in 2\Z_{\geq0}[\Sigma]$. Via the embeddings $i_{\sigma}$, we obtain a representation
\[
\xymatrix{\rho_{k,\infty}:G(\R) \ar[r]^{\prod_{\sigma}i_{\sigma}} & \prod_{\sigma}\GL_{2}(\mathbf{C})\ar[r]^{\prod_{\sigma}\rho_{k_{\sigma}}} & \Aut_{\mathbf{C}}L_{k-2}(\mathbf{C}).  }
\]
Here $L_{k-2}(\mathbf{C}):=\otimes_{\sigma\in \Sigma} L_{k_{\sigma}-2}(\mathbf{C})$. We write $\rho_{k,\infty}=\prod_{\sigma}\rho_{k,\sigma}$, where $\rho_{k,\sigma}=\rho_{k_{\sigma}}\circ i_{\sigma}$. We define $\pair{\ }{\ }_{k-2}:L_{k-2}(\mathbf{C})\times L_{k-2}(\mathbf{C})\rightarrow \mathbf{C}$ to be the pairing that is induced from $\{\pair{\ }{\ }_{k_{\sigma}-2}\}_{\sigma\in \Sigma}$.
If we let $m=\sum_{\sigma}m_{\sigma}\sigma\in \Z[\Sigma]$, then $\mathbf{C} \otimes_{\sigma}\mathbf{v}_{m_{\sigma}}$ is the eigenspace on which $\rho_{k,\infty}(t)$ acts by $(\bar t/t)^m$ for $t\in(K\otimes_{\Q}\R)^\times$.

If $A$ is a $K$-algebra and $U\subset G(\A_{F,f})$ is an open-compact subgroup, we denote by $M_{k}(U,A)$ be the space of modular forms of weight $k$ defined over $A$, consisting of functions $f:G(\A_{F,f})\rightarrow L_{k-2}(A)$ such that
\[f(\alpha g u)=\rho_{k,\infty}(\alpha)f(g) \ \hbox{for all $\alpha\in G(F)$,\ $u\in U$. }\]
The right translation makes $M_{k}(A):=\varinjlim_{U}M_{k}(U,A)$ an admissible $G(\A_{F,f})$-representation.

Let $\mathcal{A}(G)$ be the space of automorphic forms on $G(\A_{F})$. For $\mathbf{v}\in L_{k-2}(\mathbf{C})$ and $f\in M_{k}(\mathbf{C})$, we define a function $\Psi(\mathbf{v}\otimes f):G(F)\bksl G(\A_{F})\rightarrow \mathbf{C}$ by
\begin{equation}\label{eq:autoform}
\Psi(\mathbf{v}\otimes f)(g):=\pair{\rho_{k,\infty}(g_{\infty})\mathbf{v}}{f(g_{f})}_{k-2}.
\end{equation}
Then the map $\mathbf{v}\otimes f \mapsto \Psi(\mathbf{v}\otimes f)$ gives rise to a $G(\A_{F})$-equivariant morphism $L_{k-2}(\mathbf{C})\times M_{k}(\mathbf{C})\rightarrow \mathcal{A}(G)$. Let $\omega$ be a unitary Hecke character of $F^{\times}$. We let
\[M_{k}(U,\omega,\mathbf{C})=\{f\in M_{k}(U,\mathbf{C})| f(zg)=\omega(z)f(g)\hbox{ for all }z\in Z(\A_{F})\}.\]
Let $\mathcal{A}(U,\omega,\mathbf{C})$ be the space of automorphic forms on $G(\A_{F})$ of weight $k$ and central character $\omega$, consisting of functions $\Psi(\mathbf{v}\otimes f):G(\A_{F})\rightarrow \mathbf{C}$ for $f\in M_{k}(U,\omega,\mathbf{C})$ and $\mathbf{v}\in L_{k}(\mathbf{C})$. Denote by $\mathbf{1}$ the trivial character. For each integral ideal $\mathfrak{m}$ prime to $\mathfrak{n}^{-}_{b}$ in $F$, we put
\begin{align*}
M_{k}(\mathfrak{m},\mathbf{C})=& M_{k}(\widehat{R}_{\mathfrak{m}}^{\times},\mathbf{1},\mathbf{C}),\\
\mathcal{A}_{k}(\mathfrak{m},\mathbf{C})=& \mathcal{A}_{k}(\widehat{R}_{\mathfrak{m}}^{\times},\mathbf{1},\mathbf{C}).\\
\end{align*}

\section{Special value formula}

\subsection{Global setting}
Let $\pi$ be a unitary irreducible cuspidal automorphic representation on $\GL_{2}(\A_{F})$ with trivial central character. Henceforth, we make the following assumptions:
\begin{itemize}
  \item For every $\sigma\in \Sigma$, the archimedean constituent $\pi_{\sigma}$ is a discrete series of weight $k_{\sigma}$ and each $k_{\sigma}$ has the same parity;
  \item The conductor of $\pi$ is $\mathfrak{n}=\mathfrak{p}^{n_{\mathfrak{p}}}\mathfrak{n^{+}}\mathfrak{n}^{-}$;
  \item $\mathfrak{n}^{-}=\mathfrak{n}^{-}_{b}\mathfrak{n}^{-}_{c}$ with $(\mathfrak c,\mathfrak p\mathfrak n^+\mathfrak n_b^-)=1$;
  \item $\hbox{ord}_{\mathfrak{p}}\mathfrak{n}=n_{\mathfrak{p}}\leq 1 \Longleftrightarrow \mathfrak{p}^{2}\nmid \mathfrak{n}$.
\end{itemize}
Let $\pi'=\otimes \pi'_{v}$ be the unitary irreducible cuspidal automorphic representation on $G(\A_{F})$ with trivial central character attached to $\pi$ via Jacquet-Langlands correspondence. Then we have
\begin{itemize}
  \item For every $\sigma\in \Sigma$, the archimedean constituent $\pi'_{\sigma}\simeq (\rho_{k,\sigma},L_{k_{\sigma}-2}(\mathbf{C}))$, and $\pi'_{v}$ is an unramified one dimensional representation for $v\mid \mathfrak{n}^{-}_{b}$.
  \item The local constituent $\pi'_{\mathfrak{p}}=\pi_{\mathfrak{p}}$ is either an unramified principal series $\pi(\mu_{\mathfrak{p}},\nu_{\mathfrak{p}})$ or an unramified special representation $\sigma(\mu_{\mathfrak{p}},\nu_{\mathfrak{p}})$ with $\mu_{\mathfrak{p}}\nu_{\mathfrak{p}}^{-1}=\Abs_{F_{\mathfrak{p}}}.$
\end{itemize}

\subsection{$\mathfrak{p}$-stabilization of newforms}
Let $\pi'_{f}$ denote the finite constituent of $\pi'$. Let
\[\mathfrak{n}_{B}=\mathfrak{p}^{n_{\mathfrak{p}}}\mathfrak{n}^{+}\mathfrak{n}^{-}_{c}=\mathfrak{n}/\mathfrak{n}^{-}_{b},\] and let $R=R_{\mathfrak{n}_{B}}$ be the Eichler order of level $\mathfrak{n}_{B}$. The multiplicity one theorem together with our assumption in particular imply that $\pi'_{f}$ can be realized as a $unique$ $G(\A_{F,f})$-submodule $M_{k}(\pi'_{f})$ of $M_{k}(\mathbf{C})$ and $M_{k}(\mathfrak{n}_{B},\mathbf{C})[\pi'_{f}]:=M_{k}(\pi'_{f})\cap M_{k}(\mathfrak{n}_{B},\mathbf{C})$ is one dimensional.
We fix a nonzero newform $f_{\pi'}\in M_{k}(\mathfrak{n}_{B},\mathbf{C})[\pi'_{f}].$ Throughout this section, we fix $m\in \Z[\Sigma]$ such that
\[-\frac{k_{\sigma}}{2}< m_{\sigma}< \frac{k_{\sigma}}{2} \hbox{ for all $\sigma\in \Sigma$}.\]
Define the $automorphic$ $form$ $\varphi_{\pi'}^{[m]}\in \mathcal{A}_{k}(\mathfrak{n}_{B},\mathbf{C})$ by
\begin{equation}\label{eq:newform1}
\varphi_{\pi'}^{[m]}:=\Psi(\mathbf{v}_{m}^{*}\otimes f_{\pi'})\ \ (\mathbf{v}_{m}^{*}=\otimes_{\sigma\in \Sigma} \frac{\sigma(\delta)^{\frac{2-k_{\sigma}}{2}}}{\sqrt{\sigma(\beta)}^{m_\sigma}} \mathbf{v}_{m_{\sigma}}).
\end{equation}
Having fixed $m$, we simply write $\varphi_{\pi'}$ for $\varphi_{\pi'}^{[m]}$ for brevity. Set
\[\alpha_{\mathfrak{p}}:=\mu_{\mathfrak{p}}(\mathfrak{p})\abs{\mathfrak{p}}_{\mathfrak{p}}^{-\frac{1}{2}}.\]
Define the \emph{$\mathfrak{p}$-stabilization} $f_{\pi'}^{\dagger}$ with respect to $\alpha_{\mathfrak{p}}$ as follows: If $\mathfrak{p}\mid \mathfrak{n}$, let $f_{\pi'}^{\dagger}=f_{\pi'}$, and if $\mathfrak{p}\nmid \mathfrak{n}$, let
\[f_{\pi'}^{\dagger}=f_{\pi'}-\frac{1}{\alpha_{\mathfrak{p}}}\cdot \pi'(\left(
                                                                          \begin{array}{cc}
                                                                            1 & 0 \\
                                                                            0 & \varpi_{\mathfrak{p}} \\
                                                                          \end{array}
                                                                        \right)
)f_{\pi'}.\]
For $f\in M_{k}(\mathfrak{n}_{B},\mathbf{C})$, recall that the $U_{\mathfrak{p}}$-operator on $f$ is defined by
\[f|U_{\mathfrak{p}}(g):=\sum_{x\in \mathcal{O}_{F_{\mathfrak{p}}}/ \varpi_{\mathfrak{p}}\mathcal{O}_{F_{\mathfrak{p}}}}f(g\left(
                                                         \begin{array}{cc}
                                                           \varpi_{\mathfrak{p}} & x \\
                                                           0 & 1 \\
                                                         \end{array}
                                                       \right)
).\]
Thus, $f_{\pi'}^{\dagger}$ is an $U_{\mathfrak{p}}$-eigenform with eigenvalue $\alpha_{\mathfrak{p}}$. Let $\varphi_{\pi'}^{\dagger}$ be the $\mathfrak{p}$-stabilization of $\varphi_{\pi'}$ given by
\begin{equation}\label{eq:newform}
\varphi_{\pi'}^{\dagger}:=\Psi(\mathbf{v}_{m}^{*}\otimes f_{\pi'}^{\dagger}).
\end{equation}
By definition, one can verify that
\begin{equation}\label{eq:invariant}
\varphi_{\pi'}^{\dagger}(x_{n}(\gamma a u))=\varphi_{\pi'}^{\dagger}(x_{n}(a_{f}))(\overline{a_{\infty}}/ a_{\infty})^{m},
\end{equation}
where $\gamma\in K^{\times},\ a=(a_{\infty},a_{f})\in (\mathbf{C}^{\times})^{\Sigma}\times \widehat{K}^{\times},\ u\in \widehat{\mathcal{O}}_{\mathfrak{p}^n\mathfrak{c}}^{\times}$.

\subsection{The Petersson inner product of newforms on $\GL_{2}(\A_{F})$}
For each place $v$ of $F$, as before, let $d_{F_{v}}$ be a generator of $\mathcal{D}_{F_{v}}$ and let $W_{\pi_{v}}$ be the Whittaker newform normalized so that $W_{\pi_{v}}(d_{F_{v}})=1$.
Let $\varphi_{\pi}$ be the normalized new form in $\pi$. In other words,
\[\varphi_{\pi}(g):=\sum_{\alpha\in F}W_{\pi}(\left(
                                             \begin{array}{cc}
                                               \alpha & 0 \\
                                               0 & 1 \\
                                             \end{array}
                                           \right)g
)\ \ (W_{\pi}=\prod_{v}W_{\pi_{v}}).\]
Let $\tau^{\mathfrak{n}}=\prod_{v}\tau_{v}^{\mathfrak{n}}\in \GL_{2}(\A_{F})$ be the $Atkin$-$Lehner$ element defined by \[\tau_{\sigma}^{\mathfrak{n}}=\left(
                                           \begin{array}{cc}
                                             1 & 0 \\
                                             0 & -1 \\
                                           \end{array}
                                         \right)
 \hbox{ and } \tau_{v}^{\mathfrak{n}}=\left(
                                 \begin{array}{cc}
                                   0 & 1 \\
                                   -\varpi_{v}^{\hbox{ord}_{v}\mathfrak{n}} & 0 \\
                                 \end{array}
                               \right)
\] if $v$ is finite and $\varpi_{v}$ is a uniformizer of $\mathcal{O}_{F_{v}}$.
Let $d^{t}g$ be the Tamagawa measure on $\GL_{2}$. We put
\[\pair{\varphi_{\pi}}{\varphi_{\pi}}_{\GL_{2}}=\int_{\A_{F}^{\times} \GL_{2}(F)\bksl \GL_{2}(\A_{F})}\varphi_{\pi}(g)\varphi_{\pi}(g\tau^{\mathfrak{n}})d^{t}g. \]
To give a formula of $\pair{\varphi_{\pi}}{\varphi_{\pi}}_{\GL_{2}}$, we define the $\GL_{2}(F_{v})$-invariant pairing $\mathbf{b}_{v}:\mathcal{W}(\pi_{v},\psi_{v})\times \mathcal{W}(\pi_{v},\psi_{v})\rightarrow \mathbf{C}$ by
\[\mathbf{b}_{v}(W_{1},W_{2}):=\int_{F_{v}^{\times}}W_{1}(\left(
                                                            \begin{array}{cc}
                                                              a & 0 \\
                                                              0 & 1 \\
                                                            \end{array}
                                                          \right)
)W_{2}(\left(
         \begin{array}{cc}
           -a & 0 \\
           0 & 1 \\
         \end{array}
       \right)
)d^{\times}a.\]
The convergence of this integral follows from the fact that $\pi_{v}$ is the local constituent of a unitary cuspidal automorphic representation.

Let $\parallel \varphi_{\pi} \parallel_{v}$ be the local norm of $\varphi_{\pi}$ at $v$ defined by
\[\parallel \varphi_{\pi} \parallel_{v}:=\frac{\zeta_{F_{v}}(2)}{\zeta_{F_{v}}(1)L(1,\Ad\pi_{v})}\cdot \mathbf{b}_{v}(W_{\pi_{v}},\pi(\tau_{v}^{\mathfrak{n}})W_{\pi_{v}}).\]

It follows from \cite[Proposition 5]{Waldsupurger:Central_value} that
\begin{equation}\label{eq:GL2norm}
\pair{\varphi_{\pi}}{\varphi_{\pi}}_{\GL_{2}}=\frac{2L(1,\Ad\pi)}{\zeta_{F}(2)}\cdot \prod_{v}\parallel \varphi_{\pi} \parallel_{v}.
\end{equation}
Here $\Ad\pi$ is the adjoint representation associated to $\pi$ in \cite{Jac:GL2toGL3}.

Define the \emph{local root number} $\epsilon(\pi_{v})$ by
\[\epsilon(\pi_{v}):=\epsilon(\frac{1}{2},\pi_{v},\psi_{v})\in \{\pm1\}.\]
The following lemma is well-known.

\begin{lm}\label{L:atkinaction}
Let $v$ be a finite place. We have $\pi(\tau_{v}^{\mathfrak{n}})W_{\pi_{v}}=\epsilon(\pi_{v})\cdot W_{\pi_{v}}$.
\end{lm}
\begin{proof}
This is \cite[Lemma 3.2]{Hsieh_Chida}.
\end{proof}

Recall that when $\pi_{v}=\pi(\mu_{v},\nu_{v})$ is unramified, the normalized newform $W_{\pi_{v}}$ is given by
\[W_{\pi_{v}}(\left(
                \begin{array}{cc}
                  a & 0 \\
                  0 & 1 \\
                \end{array}
              \right)
)=W^{0}_{\pi_{v}}(\left(
                    \begin{array}{cc}
                      ad_{F_{v}}^{-1} & 0 \\
                      0 & 1 \\
                    \end{array}
                  \right)
),\]
where
\begin{equation}\label{eq:vector0}
W^{0}_{\pi_{v}}(\left(
                  \begin{array}{cc}
                    a & 0 \\
                    0 & 1 \\
                  \end{array}
                \right)
)=\frac{\mu_{1}(a\varpi_{v})-\mu_{2}(a\varpi_{v})}{\mu_{1}(\varpi_{v})-\mu_{2}(\varpi_{v})}\cdot \abs{a}_{v}^{\frac{1}{2}}\cdot \mathbb{I}_{\mathcal{O}_{F_{v}}}(a).
\end{equation}

If $\pi_{v}=\sigma(\mu_{v},\nu_{v})$ is a special representation with unramified character $\mu_{v}$ and $\mu_{v}\nu_{v}^{-1}=\Abs$, $W_{\pi_{v}}$ is given by
\[W_{\pi_{v}}(\left(
                \begin{array}{cc}
                  a & 0 \\
                  0 & 1 \\
                \end{array}
              \right)
)=W^{0}_{\pi_{v}}(\left(
                    \begin{array}{cc}
                      ad_{F_{v}}^{-1} & 0 \\
                      0 & 1 \\
                    \end{array}
                  \right)
),\] where

\begin{equation}\label{eq:vector1}
W^{0}_{\pi_{v}}(\left(
              \begin{array}{cc}
                a & 0 \\
                0 & 1 \\
              \end{array}
            \right)
)=\mu_{v}\Abs_{v}^{\frac{1}{2}}(a)\mathbb{I}_{\mathcal{O}_{F_{v}}}(a).
\end{equation}

\begin{lm}\label{L:localnorm}
We have $\parallel \varphi_{\pi} \parallel_{v}=\rmN\mathcal{D}_{F_{v}}^{-\frac{1}{2}}$ for finite $v\nmid \mathfrak{n}$ and $\lVert \varphi_{\pi} \rVert_{\sigma}=2^{-k_{\sigma}-1}$. If $v\mid \mathfrak{n}^{-}$, then
\[\parallel \varphi_{\pi} \parallel_{v}=\frac{\epsilon(\pi_{v})}{1+\abs{\varpi_{v}}_{v}} \cdot \rmN\mathcal{D}_{F_{v}}^{-\frac{1}{2}}.\]
\end{lm}
\begin{proof}
Suppose that $v=\sigma\in \Sigma$. Recall that
\[L(1,\Ad_{\pi_{\sigma}})=2^{1-k_{\sigma}}\pi^{-(k_{\sigma}+1)}\Gamma(k_{\sigma}).\]
On the other hand,
\begin{align*}
\mathbf{b}_{\sigma}(W_{\pi_{\sigma}},\pi(\tau_{\sigma}^{\mathfrak{n}})W_{\pi_{\sigma}})=& \int_{\R^{\times}}a^{k_{\sigma}}e^{-4\pi a}d^{\times}a\\
=& (4\pi)^{-k_{\sigma}}\int_{0}^{\infty}a^{k_{\sigma}}e^{-a}d^{\times}a\\
=& (4\pi)^{-k_{\sigma}}\Gamma(k_{\sigma})
\end{align*}
Therefore, \[\parallel\varphi_{\pi}\parallel_{\sigma}=2^{-k_{\sigma}-1}.\]
Suppose that $v\nmid \mathfrak{n}$.
Let $\alpha=\mu_{1}(\varpi_{v})$ and $\beta=\mu_{2}(\varpi_{v})$. We compute
\begin{align*}
\mathbf{b}(W_{\pi_{v}},W_{\pi_{v}}) =& \int_{F_{v}^{\times}}W^{0}_{\pi_{v}}(\left(
                                                                              \begin{array}{cc}
                                                                                xd_{F_{v}}^{-1} & 0 \\
                                                                                0 & 1 \\
                                                                              \end{array}
                                                                            \right)
)W^{0}_{\pi_{v}}(-\varpi_{v}^{c}x\left(
                                   \begin{array}{cc}
                                     -xd_{F_{v}}^{-1} & 0 \\
                                     0 & 1 \\
                                   \end{array}
                                 \right)
)d^{\times}x
\\
 =& \int_{F_{v}^{\times}}W^{0}_{\pi_{v}}(x\left(
                                            \begin{array}{cc}
                                              x & 0 \\
                                              0 & 1 \\
                                            \end{array}
                                          \right)
 )W^{0}_{\pi_{v}}(\left(
                    \begin{array}{cc}
                      -x & 0 \\
                      0 & 1 \\
                    \end{array}
                  \right)
 )d^{\times}x\\
  =&\int_{\mathcal{O}_{F_{v}}\setminus \{0\}}\frac{\mu_{1}(x\varpi_{v})-\mu_{2}(x\varpi_{v})}{\mu_{1}(\varpi_{v})-\mu_{2}(\varpi_{v})} \frac{\mu_{1}(-x\varpi_{v})-\mu_{2}(-x\varpi_{v})}{\mu_{1}(\varpi_{v})-\mu_{2}(\varpi_{v})}\abs{x}d^{\times}x\\
=&\sum_{n=0}^{\infty}\abs{\varpi_{v}}^{n}\frac{\alpha^{n+1}-\beta^{n+1}}{\alpha-\beta}\cdot \frac{\beta^{-(n+1)}-\alpha^{-(n+1)}}{\beta^{-1}-\alpha^{-1}}\cdot \vol(\mathcal{O}_{F_{v}}^{\times},d^{\times}x)
\\ =& \sum_{n=0}^{\infty}\abs{\varpi_{v}}^{n}\frac{\alpha^{n+1}-\beta^{n+1}}{\alpha-\beta}\cdot \frac{\alpha^{-(n+1)}-\beta^{-(n+1)}}{\alpha^{-1}-\beta^{-1}}\cdot \vol(\mathcal{O}_{F_{v}}^{\times},d^{\times}x)
\\ =& \frac{\alpha \beta}{(-1)(\alpha-\beta)^{2}}(-\frac{\alpha \beta^{-1}}{1-\alpha\beta^{-1}\abs{\varpi_{v}}_{v}}-\frac{\alpha^{-1}\beta}{1-\alpha^{-1}\beta\abs{\varpi_{v}}_{v}}+\frac{1}{1-\abs{\varpi_{v}}_{v}}\\
&+\frac{1}{1-\abs{\varpi_{v}}_{v}})\vol(\mathcal{O}_{F_{v}}^{\times},d^{\times}x)
\\ =& \frac{1+\abs{\varpi_{v}}_{v}}{(1-\abs{\varpi_{v}}_{v})(1-\alpha^{-1}\beta\abs{\varpi_{v}}_{v})(1-\alpha\beta^{-1}\abs{\varpi_{v}}_{v})}\vol(\mathcal{O}_{F_{v}}^{\times},d^{\times}x)
\\ =& \frac{L(1,\Ad\pi_{v})}{\zeta_{F_{v}}(2)}\zeta_{F_{v}}(1)\cdot \rmN\mathcal{D}_{F_{v}}^{-\frac{1}{2}}.
\end{align*}
Suppose that $v\mid \mathfrak{n}^{-}$. Then
\begin{align*}
\mathbf{b}_{v}(W_{\pi_{v}},\pi(\tau_{v}^{\mathfrak{n}})W_{\pi_{v}})=& \int_{F_{v}^{\times}}W_{\pi_{v}}(\left(
                                                                                                         \begin{array}{cc}
                                                                                                            a&0 \\
                                                                                                            0&1 \\
                                                                                                         \end{array}
                                                                                                       \right)
)\cdot \pi(\tau_{v}^{\mathfrak{n}})W_{\pi_{v}}(\left(
                                                 \begin{array}{cc}
                                                   -a & 0 \\
                                                   0 & 1 \\
                                                 \end{array}
                                               \right)
)d^{\times}a\\
=& \epsilon(\frac{1}{2},\pi_{v},\psi_{v})\cdot \int_{F_{v}^{\times}}W_{\pi_{v}}(\left(
                                                                                                         \begin{array}{cc}
                                                                                                            a&0 \\
                                                                                                            0&1 \\
                                                                                                         \end{array}
                                                                                                       \right)
)W_{\pi_{v}}(\left(
                                                                                                         \begin{array}{cc}
                                                                                                            a&0 \\
                                                                                                            0&1 \\
                                                                                                         \end{array}
                                                                                                       \right)
)d^{\times}a\\
=& \epsilon(\frac{1}{2},\pi_{v},\psi_{v})\cdot \sum_{n=0}^{\infty}\int_{\varpi_{v}^{n}\mathcal{O}_{v}^{\times}}\mu_{v}^{2}\Abs(a)d^{\times}a\\
=& \epsilon(\frac{1}{2},\pi_{v},\psi_{v})\cdot \frac{\rmN\mathcal{D}_{F_{v}}^{-\frac{1}{2}}}{1-\abs{\varpi_{v}}_{v}^{2}}\\
=& \epsilon(\frac{1}{2},\pi_{v},\psi_{v})\cdot L(1,\Ad\pi_{v})\cdot \rmN\mathcal{D}_{F_{v}}^{-\frac{1}{2}}.
\end{align*}
\end{proof}

The \emph{Petersson inner product} $\lVert \varphi_{\pi} \rVert_{\Gamma_{0}(\mathfrak{n})}$ of $\varphi_{\pi}$ is defined by
\[\parallel \varphi_{\pi} \parallel_{\Gamma_{0}(\mathfrak{n})}:=\frac{1}{u_{0}(\mathfrak{n})}\cdot \int_{\A_{F}^{\times} \GL_{2}(F)\bksl \GL_{2}(\A_{F})}\abs{\varphi_{\pi}(g)}^{2}d^{t}g, \]
where $u_{0}(\mathfrak{n})^{-1}=\zeta_{F}(2)\cdot \rmN\mathfrak{n}\cdot \prod_{v\mid \mathfrak{n}}(1+\abs{\varpi_{v}}_{v})$.
We have the following proposition:

\begin{prop}\label{P:Ladjoint}
We have \[L(1,\Ad\pi)=\lVert \varphi_{\pi} \rVert_{\Gamma_{0}(\mathfrak{n})}\cdot \frac{2^{k}\cdot 2^{d-1}}{\rmN\mathfrak{n}}\cdot \prod_{v\nmid\mathfrak{n}}\rmN\mathcal{D}_{F_{v}}^{\frac{1}{2}}
\prod_{v\mid \mathfrak{n}^{-}} \rmN\mathcal{D}_{F_{v}}^{\frac{1}{2}} \prod_{v\mid\mathfrak{p}^{n_{\mathfrak{p}}}\mathfrak{n}^{+}}\frac{\epsilon(\pi_{v})}{(1+\abs{\varpi_{v}}_{v})\lVert \varphi_{\pi} \rVert_{v}}.\]
\end{prop}
\begin{proof}
Combine \eqref{eq:GL2norm} with \lmref{L:localnorm}. The
Atkin--Lehner action gives
\[
 \pair{\varphi_\pi}{\varphi_\pi}_{\GL_2}
 =\left(\prod_{v<\infty}\epsilon(\pi_v)\right)
   u_0(\mathfrak n)\lVert\varphi_\pi\rVert_{\Gamma_0(\mathfrak n)}.
\]
At $v\mid\mathfrak n^-$ the sign cancels the one in the local
norm, while $1+q_v^{-1}$ cancels the corresponding level factor
in $u_0(\mathfrak n)$. The archimedean norms contribute
$2^{-\kappa-d}$, where $\kappa=\sum_\sigma k_\sigma$. Solving for
$L(1,\Ad\pi)$ gives the formula.
\end{proof}

\subsection{Local toric integrals}
For each place $v$ of $F$, denote by $\pi'_{v}$ the local constituent of $\pi'$ at $v$.
\begin{defn}\label{D:newvector}Define the \emph{new vector} $\varphi_{v}\in \pi'_{v}$ as follows:
\begin{itemize}
  \item if $v=\sigma$, then $\varphi_{v}$ is a multiple of $\mathbf{v}_{m_{\sigma}}\in L_{k_{\sigma}-2}(\mathbf{C})\simeq \pi'_{\sigma}$,
  \item if $v\mid \mathfrak{n}^{-}_{b}$, then $\varphi_{v}$ is a basis of the one dimensional representation $\pi'_{v}$,
  \item if $v\nmid \mathfrak{n}^{-}_{b}$, then $\varphi_{v}$ is fixed by $U_{0}(\mathfrak{n})_{v}$.
\end{itemize}
\end{defn}

Let $\varphi_{v}^{\dagger}=\varphi_{v}$ if either $v\neq \mathfrak{p}$ or $v=\mathfrak{p}\mid \mathfrak{n}$ and let \[\varphi_{v}^{\dagger}=\varphi_{v}-\frac{1}{\alpha_{\mathfrak{p}}}\cdot \pi(\left(
                                                                                   \begin{array}{cc}
                                                                                     1 & 0 \\
                                                                                     0 & \varpi_{\mathfrak{p}} \\
                                                                                   \end{array}
                                                                                 \right)
)\varphi_{v} \ \hbox{if }v=\mathfrak{p}\nmid \mathfrak{n}.\]

Define the local \emph{Atkin-Lehner} element $\tau_{v}^{\mathfrak{n}_{B}}\in G(F_{v})$ as follows: $\tau_{v}^{\mathfrak{n}_{B}}=J$ for either $v=\sigma$ or $v\mid \mathfrak{n}^{-}_{b}$, $\tau_{v}^{\mathfrak{n}_{B}}=1$ for finite $v\nmid \mathfrak{n}$ and $\tau_{v}^{\mathfrak{n}_{B}}=\left(
                                                                                                    \begin{array}{cc}
                                                                                                      0 & 1 \\
                                                                                                      -\varpi_{v}^{\hbox{ord}_{v}\mathfrak{n}_{B}} & 0 \\
                                                                                                    \end{array}
                                                                                                  \right)
$ if $v\mid \mathfrak{n}_{B}$. Let $\tau^{\mathfrak{n}_{B}}:=\prod \tau_{v}^{\mathfrak{n}_{B}}\in G(\A_{F})$.
Since $\pi'$ has trivial central character, $\pi'_{v}$ is self-dual. Hence, there exists a non-degenerate $G(F_{v})$-equivariant pairing $\pair{\ }{\ }_{v}:\pi'_{v}\times \pi'_{v}\rightarrow \mathbf{C}$. The pairing is unique up to a nonzero scalar.

For $g\in G(F_{v})$ and a character $\chi:K_{v}^{\times}\rightarrow \mathbf{C}^{\times}$, we define the \emph{local toric integral} for the new vector $\varphi_{v}$ by
\[\mathcal{P}(g,\varphi_{v},\chi)=\frac{L(1,\Ad\pi_{v})L(1,\tau_{K_{v}/F_{v}})}{\zeta_{F_{v}}(2)L(\frac{1}{2},\pi_{K_{v}}\otimes \chi)}\cdot \int_{K_{v}^{\times}/F_{v}^{\times}}\frac{\pair{\pi'(tg)\varphi_{v}^{\dagger}}{\pi'(Jg)\varphi_{v}^{\dagger}}_{v}}{\pair{\varphi_{v}}{\pi'(\tau_{v}^{\mathfrak{n}_{B}})\varphi_{v}}_{v}}\cdot \chi(t)dt.\]
An important observation is that the number $\mathcal{P}(g,\varphi_{v},\chi)$ does not depend on the choice of the pairing $\pair{\ }{\ }_{v}$, only depending on $\chi$ and the line spanned by $\varphi_{v}$.

\subsection{Waldspurger's formula}
Let $\chi:K^{\times}\bksl \A_{K}^{\times}\rightarrow \mathbf{C}^{\times}$ be an anticyclotomic Hecke character of archimedean weight $(m,-m)$ ($m=\sum m_{\sigma}\sigma\in \Z[\Sigma]$). Namely,
\[\chi|_{\A_{F}^{\times}}=\mathbf{1}, \hbox{ and }\chi_{\sigma}(z)=(z/\overline{z})^{m_{\sigma}}\ (-k_{\sigma}/2<m_{\sigma}<k_{\sigma}/2).\]
Let $\pi_{K}$ be the automorphic representation on $\GL_{2}(\A_{K})$ via the quadratic base change of $\pi$ and let $L(s,\pi_{K}\otimes\chi)$ be the automorphic $L$-function of $\pi_{K}\otimes \chi$, which satisfies the functional equation
\[L(s,\pi_{K}\otimes \chi)=\epsilon(s,\pi_{K}\otimes\chi)L(1-s,\pi_{K}^{\vee}\otimes \chi^{-1}),\]
where $\epsilon(s,\pi_{K}\otimes\chi)=\prod_{v}\epsilon(s,\pi_{K_{v}}\otimes \chi_{v},\psi_{v})$ is the product of local epsilon factors. Let $\mathcal{A}(\pi')$ be the automorphic realization of $\pi'$ in $\mathcal{A}(G)$. For $\varphi\in \mathcal{A}(G)$ and $g\in G(\A_{F})$, define the \emph{global toric period integral} by
\[\mathcal P(g,\varphi,\chi)=P(g,\varphi,\chi):=\int_{K^{\times}\A_{F}^{\times}\bksl \A_{K}^{\times}}\varphi(tg)\chi(t)dt.\]
Here $dt$ is the quotient measure induced by the local measures of \S2.2. For $\varphi_{1},\varphi_{2}\in \mathcal{A}(\pi')$, we define the $G(\A_{F})$-equivalent pairing:
\[\pair{\varphi_{1}}{\varphi_{2}}_{G}:=\int_{G(F)Z(\A_{F})\bksl G(\A_{F})}\varphi_{1}(g)\varphi_{2}(g)dg,\]
where $dg$ is the Tamagawa measure on $G/Z$. By the newform theory \cite{Casselman:Atkin-Lehner}, $\varphi_{\pi'}$ is characterized uniquely up to a scalar by the equation $\pi'(\widehat{R}^{\times})\varphi_{\pi'}=\varphi_{\pi'}$ and $\pi'_{\sigma}(t)\varphi_{\pi'}=(\overline{t}/t)^{m_{\sigma}}\varphi_{\pi'}$ for $\sigma\in \Sigma$ and $t\in \mathbf{C}^{\times}$, so we have $\pi'(\tau^{\mathfrak{n}_{B}})\varphi_{\pi'}(g)=C\cdot \overline{\varphi_{\pi'}(g)}$ for some $C\in \mathbf{C}^{\times}$. This in particular implies that
\[\pair{\varphi_{\pi'}}{\pi'(\tau^{\mathfrak{n}_{B}})\varphi_{\pi'}}_{G}\neq 0.\]
Since $\pair{\ }{\ }_{G}$ is a nonzero multiple of $\otimes_{v}\pair{\ }{\ }_{v}$, we have
\[\pair{\varphi_{v}}{\pi'(\tau_{v}^{\mathfrak{n}_{B}})\varphi_{v}}_{v}\neq 0\hbox{ for each place $v$}.\]

We use the following version of Waldspurger's formula, which expresses the global toric period integral as a product of local toric integrals.

\begin{prop}\label{P:Waldspurger}
We have
\[\frac{P(\varsigma^{(n)},\varphi_{\pi'}^{\dagger},\chi)^{2}}{\pair{\varphi_{\pi'}}{\pi'(\tau^{\mathfrak{n}_{B}})\varphi_{\pi'}}_{G}}=\frac{\zeta_{F}(2)}{2L(1,\Ad\pi)}\cdot L(\frac{1}{2},\pi_{K}\otimes\chi)\cdot \prod_{v}\mathcal{P}(\varsigma_{v}^{(n)},\varphi_{v},\chi_{v}),\]
where $v$ runs through all places of $F$.
\end{prop}
\begin{proof}
Fix an isomorphism $i:\pi'\simeq \otimes_{v}\pi'_{v}$ such that $i(\varphi_{\pi'})=\otimes_{v}\varphi_{v}$ for $\varphi_{v}$ chosen in \defref{D:newvector}. Set $\varphi_{1}=\pi'(\varsigma^{(n)})\varphi^{\dag}_{\pi'}$, $\varphi_{2}=\pi'(J\varsigma^{(n)})\varphi^{\dag}_{\pi'}$, $\varphi_{3}=\varphi_{\pi'}$ and $\varphi_{4}=\pi'(\tau^{\mathfrak{n}_{B}})\varphi_{\pi'}$. Write $i(\varphi_{j})=\otimes_v\varphi_{j,v}$ and let $\overline{\chi}$ be the character defined by $\overline{\chi}(t):=\chi(\overline{t})$. Note that $P(1,\varphi_{1},\chi)=P(\varsigma^{(n)},\varphi_{\pi'}^{\dag},\chi)$ and
\begin{align*}
P(1,\varphi_{2},\overline{\chi})=& \int_{K^{\times}\A_{F}^{\times}\bksl \A_{K}^{\times}}\varphi^{\dag}_{\pi'}(tJ\varsigma^{(n)})\chi(\overline{t})dt\\
=& \int_{K^{\times}\A_{F}^{\times}\bksl \A_{K}^{\times}}\varphi^{\dag}_{\pi'}(J\overline{t}\varsigma^{(n)})\chi(\overline{t})dt\\
=& \int_{K^{\times}\A_{F}^{\times}\bksl \A_{K}^{\times}}\varphi^{\dag}_{\pi'}(\overline{t}\varsigma^{(n)})\chi(\overline{t})dt\\
=& \int_{K^{\times}\A_{F}^{\times}\bksl \A_{K}^{\times}}\varphi^{\dag}_{\pi'}(t\varsigma^{(n)})\chi(t)dt\\
=&P(\varsigma^{(n)},\varphi_{\pi'}^{\dag},\chi).
\end{align*}
It follows from Waldspurger's formulae \cite[Proposition 4, Proposition 5, Lemma 7]{Waldsupurger:Central_value} that if $\pair{\varphi_{3}}{\varphi_{4}}_{G}\neq 0$, then
\[\frac{P(1,\varphi_{1},\chi)P(1,\varphi_{2},\overline{\chi})}{\pair{\varphi_{3}}{\varphi_{4}}_{G}}=\frac{\zeta_{F}(2)L(\frac{1}{2},\pi_{K}\otimes\chi)}{2L(1,\Ad\pi)}\cdot \prod_{v}P_{v}(\varphi_{1},\varphi_{2},\varphi_{3},\varphi_{4},\chi),\]
where
\begingroup\small
\[
\begin{aligned}
P_v(\varphi_1,\varphi_2,\varphi_3,\varphi_4,\chi)
&=\frac{L(1,\Ad\pi_v)L(1,\tau_{K_v/F_v})}
{\zeta_{F_v}(2)L(\tfrac12,\pi_{K_v}\otimes\chi_v)}\\
&\quad{}\cdot\int_{K_v^\times/F_v^\times}
\frac{\pair{\pi'_v(t)\varphi_{1,v}}{\varphi_{2,v}}_v}
{\pair{\varphi_{3,v}}{\varphi_{4,v}}_v}\chi_v(t)\,dt .
\end{aligned}
\]

\endgroup
Moreover, $P_{v}(\varphi_{1},\varphi_{2},\varphi_{3},\varphi_{4},\chi)=1$ for all but finitely many $v$. The proposition follows immediately.
\end{proof}

\subsection{Local toric integrals at places $v\nmid \mathfrak p\mathfrak n^+\mathfrak{n}^{-}_{b}$}

In this subsection, we compute the local toric integrals $\mathcal{P}(\varsigma_{v}^{(n)},\varphi_{v},\chi_{v})$ at places $v$ such that $v\nmid \mathfrak p\mathfrak n^+\mathfrak{n}^{-}_{b}$.

Recall that if $\pi_{v}=\pi(\mu_{v},\nu_{v})$ is unramified, $\varphi_{v}\in \mathcal{K}(\pi_{v},\psi_{v})$ is given by
$\varphi_{v}(a)=\varphi^{0}_{v}(d_{F_{v}}^{-1}a)$ where
\begin{equation}\label{eq:vector0-local}
\varphi_{v}^{0}(a):=\frac{\mu_{1}(a\varpi_{v})-\mu_{2}(a\varpi_{v})}{\mu_{1}(\varpi_{v})-\mu_{2}(\varpi_{v})}\cdot \abs{a}_{v}^{\frac{1}{2}}\cdot \mathbb{I}_{\mathcal{O}_{v}}(a).
\end{equation}
If $\pi_{v}=\sigma(\mu_{v},\nu_{v})$ is a special representation with unramified character $\mu_{v}$ and $\mu_{v}\nu_{v}^{-1}=\Abs$, $\varphi_{v}$ is given by $\varphi_{v}(a)=\varphi^{0}_{v}(d_{F_{v}}^{-1}a)$ where
\begin{equation}\label{eq:vector1-local}
\varphi_{v}^{0}(a)=\mu_{v}\Abs^{\frac{1}{2}}_{v}(a)\mathbb{I}_{\mathcal{O}_{v}}(a).
\end{equation}
At a split place, identify $K_v^\times/F_v^\times$ with $F_v^\times$
by $(a,b)\mapsto a/b$. Denote the volume of $\mathcal O_{F_v}^\times$
for this quotient measure by
$h_v=(\rmN\mathcal D_{F_v})^{-1/2}$. For the Whittaker calculation
we use an additive character of conductor $\mathcal O_{F_v}$ and
multiplicative measure of unit volume on $\mathcal O_{F_v}^\times$.
Scaling the invariant pairing has no effect on its quotient in \S4.4.
The torus measure contributes one factor of $h_v$.

\begin{prop}\label{P:toricsplit}
Let $v=w\bar w\nmid\mathfrak p\mathfrak n^+\mathfrak c^+$ be split.
Choose an integral diagonalizing matrix $s_v$ and write
\[
 s_v^{-1}i_v(J)s_v=\begin{pmatrix}0&A_v\\B_v&0\end{pmatrix}.
\]
Then $\mathcal P(1,\varphi_v,\chi_v)=h_v\chi_w(A_v/B_v)$.
In particular, the factor is $h_v$ when $A_v/B_v$ is a unit.
\end{prop}
\begin{proof}
The two integral idempotents of $\mathcal O_{K_v}$ split the standard
lattice into two free summands of rank one. Taking their generators as
columns gives $s_v\in\GL_2(\mathcal O_{F_v})$. The relation
$Jt=\bar tJ$ gives the displayed matrix. On the spherical vector its
action agrees with that of $d(A_v/B_v)$, since $j$ fixes the vector
and the centre acts trivially. Moving $d(A_v/B_v)$ to the first
argument of the pairing and changing variables gives
$\chi_w(A_v/B_v)$. The two Mellin integrals for the remaining pairing
are $L(\tfrac12,\pi_v\otimes\chi_w)$ and
$L(\tfrac12,\pi_v\otimes\chi_w^{-1})$. Their product cancels the
base change factor. By \lmref{L:localnorm} the unit-volume pairing
of the spherical vector with itself is
$\zeta_{F_v}(1)L(1,\Ad\pi_v)/\zeta_{F_v}(2)$, which cancels the
remaining normalizing factor. Restoring the quotient measure gives
$h_v$.
\end{proof}

Put
\begin{equation}\label{eq:Jphase}
 \xi_J(\chi)=
 \prod_{\substack{v=w\bar w\\ v\nmid\mathfrak p\mathfrak n^+\mathfrak c^+}}
       \chi_w(A_v/B_v).
\end{equation}
This product is finite since $i_v(J)$ is integral and invertible at
almost all places. Rescaling either column by a unit or interchanging
the two columns leaves the factor unchanged.

Now, we assume that $v$ is non-split.
For the next two calculations we use \cite[Propositions 3.8 and 3.9]{Hsieh:VBDP}.

\begin{prop}\label{P:toricnonsplit1} Suppose that $\pi_{v}$ is an unramified principal series. Then
\[
\mathcal{P}(\varsigma_{v},\varphi_{v},\chi_{v})= \rmN\mathcal{D}_{K_{v}}^{-\frac{1}{2}} \cdot \rmN\mathcal{D}_{F_{v}}^{\frac{1}{2}}\cdot \begin{cases}
1 & \hbox{if $c_{v}=0$,}\\
L(1,\tau_{K_{v}/F_{v}})^{2}\cdot \abs{\varpi_{v}}^{c_{v}}_{v} & \hbox{if $c_{v}>0$.}
\end{cases}
\]
\end{prop}

\begin{prop}\label{P:toricnonsplit2}
Suppose that $\pi_{v}$ is an unramified special representation. Then
\begin{align*}
&\mathcal{P}(\varsigma_{v},\varphi_{v},\chi_{v})\\
=&  \frac{1+\abs{\varpi_{v}}_{v}}{\epsilon(\pi_{v})} \cdot \rmN\mathcal{D}_{K_{v}}^{-\frac{1}{2}} \cdot \rmN\mathcal{D}_{F_{v}}^{\frac{1}{2}}\cdot \begin{cases}
2 & \hbox{if $c_{v}=0$ and $v$ is ramified,}\\
L(1,\tau_{K_{v}/F_{v}})^{2}\cdot \abs{\varpi_{v}}^{c_{v}}_{v} & \hbox{if $c_{v}>0$.}
\end{cases}
\end{align*}
\end{prop}

\subsection{Local toric integrals at $v\mid \mathfrak p\mathfrak n^+$}
The results in this subsection are taken from \cite[\S 3.6]{Hsieh_Chida} where they computed $\mathcal{P}(\varsigma_{v}^{(n)},\varphi_{v},\chi_{v})$ using the Whittaker model for $v\mid  \mathfrak p\mathfrak n^+$.

\begin{prop}\label{P:toricp1}
Let $v\mid \mathfrak{n}^{+}$. Write $v=w\overline{w}$ in $K$ with $w\mid \mathfrak{N}^{+}$. If $\chi_v$ is unramified, then we have
\[\mathcal{P}(\varsigma_{v},\varphi_{v},\chi_{v})=\frac{\epsilon(\pi_v)}{\parallel \varphi_{\pi} \parallel_{v}}\cdot\chi_{w}(\mathfrak{N}^{+})\cdot \rmN\mathcal{D}_{F_{v}}^{-1}.\]
\end{prop}

Now, we assume $v=\mathfrak{p}$.
\begin{defn}
Let $s$ be the local conductor exponent of $\chi_{\mathfrak p}$. Define the \emph{$\mathfrak{p}$-adic multiplier} $e_{\mathfrak{p}}(\pi,\chi)$ by
\[e_{\mathfrak{p}}(\pi,\chi)=\begin{cases}
1 & \hbox{if $\chi_{\mathfrak p}$ is ramified;}\\
(1-\alpha_{\mathfrak{p}}^{-1}\chi(\mathfrak{P}))(1-\alpha_{\mathfrak{p}}^{-1}\chi(\overline{\mathfrak{P}})) & \text{if }s=0,\ \mathfrak p=\mathfrak P\overline{\mathfrak P},\\
1-\alpha_{\mathfrak{p}}^{-2} & \text{if }s=0,\ \mathfrak p\text{ is inert},\\
1-\alpha_{\mathfrak{p}}^{-1}\chi(\mathfrak{P}) & \text{if }s=0,\ \mathfrak p=\mathfrak P^2.
\end{cases}
\]
\end{defn}

\begin{prop}\label{P:toricp}
Suppose $\chi_{\mathfrak p}$ has conductor
$\varpi_{\mathfrak p}^s\mathcal O_{K_{\mathfrak p}}$.
Put $n=\max\{1,s\}$ and $q_{\mathfrak p}=\rmN\mathfrak p$. Then
\begin{align*}
 &\mathcal P(\varsigma_{\mathfrak p}^{(n)},\varphi_{\mathfrak p},
                \chi_{\mathfrak p})\lVert\varphi_\pi\rVert_{\mathfrak p}\\
 &\quad=(\rmN\mathcal D_{K_{\mathfrak p}})^{-1/2}
  e_{\mathfrak p}(\pi,\chi)^{2-n_{\mathfrak p}}
  L(1,\tau_{K_{\mathfrak p}/F_{\mathfrak p}})^2
  \begin{cases}
   \alpha_{\mathfrak p}^2 q_{\mathfrak p}^{-2}&s=0,\\
   q_{\mathfrak p}^{-s}&s>0 .
  \end{cases}
\end{align*}

\end{prop}

\subsection{Special value formula}

Choose representatives $\mathrm{Cl}(R)$ for
$B^\times\bksl\widehat B^\times/\widehat R^\times\widehat F^\times$.
For $g\in\mathrm{Cl}(R)$ put
$\Gamma_g=(B^\times\cap g\widehat R^\times g^{-1}\widehat F^\times)/F^\times$.
Define
\[
 \pair{f_{\pi'}}{f_{\pi'}}_R
 =\sum_{g\in\mathrm{Cl}(R)}\frac{1}{\#\Gamma_g}
   \pair{f_{\pi'}(g)}{f_{\pi'}(g\tau^{\mathfrak n_B})}_k .
\]
Write $\epsilon_v(\pi_K,\chi)=
\epsilon(\tfrac12,\pi_{K_v}\otimes\chi_v,\psi_{K_v})$
for the local root number.

For a finite place $v$ put $L_v=L(1,\tau_{K_v/F_v})$,
$h_v=(\rmN\mathcal D_{F_v})^{-1/2}$ and
$t_v=(\rmN\mathcal D_{K_v})^{-1/2}h_v^{-1}$.
Thus $t_v=h_v$ at a split place. Define
\begin{equation}\label{eq:tame-factors}
 \mathcal E^\pm(\mathfrak c)
 =\prod_{v\mid\mathfrak c^\pm}q_v^{-c_v}L_v^2,\qquad
 \mathcal E^+(\mathfrak c)
 =\frac{1}{\rmN\mathfrak c^+}
   \prod_{v\mid\mathfrak c^+}(1-q_v^{-1})^{-2}.
\end{equation}
Write $\kappa=\sum_\sigma k_\sigma$,
$r_0=\#\{v:v\mid(\mathfrak n_b^-,D_{K/F})\}$ and
$r_1=\#\{v:v\mid\mathfrak n_c^-,\ v\nmid\mathfrak c^-\}$.
Write $m_R=\sum_{g\in\mathrm{Cl}(R)}1/\#\Gamma_g$ and put
\[
 H_R=\prod_{v\mid\mathfrak n_b^-}(1-q_v^{-1})
     \prod_{v\mid\mathfrak n_B}(1+q_v^{-1}),\qquad
 A_R=\frac{\sqrt{D_F}\,\zeta_F(2)\rmN\mathfrak n\,H_R}
              {2^d\pi^d m_R}.
\]
Here $\zeta_F(2)$ includes the archimedean factors of \S2.2.

\begin{thm}\label{T:toricp}
Assume \eqref{ST} and the hypotheses of \S4.1. Let $\chi=\chi_t\nu$ have
conductor $\mathfrak p^s\mathfrak c^+\mathfrak c^-$ and weight
$(m,-m)$ as in \S4.5. Put $n=\max\{1,s\}$ and use
\eqref{eq:split-Gross-point} at $v\mid\mathfrak c^+$. Then
\begin{equation}\label{eq:special-value}
\begin{aligned}
 \frac{\mathcal P(\varsigma^{(n)},\varphi_{\pi'}^\dagger,\chi)^2}
      {\pair{f_{\pi'}}{f_{\pi'}}_R}
 &=\frac{2^{1-\kappa+r_0+r_1}(-1)^m\delta^{2-k} A_R}
          {\sqrt{D_K}\sqrt{D_F}}
   \frac{L(\tfrac12,\pi_K\otimes\chi)}
        {\lVert\varphi_\pi\rVert_{\Gamma_0(\mathfrak n)}}\\
 &\quad{}\cdot \xi_J(\chi)\chi(\mathfrak N^+)
     \prod_{v\mid\mathfrak p\mathfrak n_c^-}\epsilon(\pi_v)
       \,\mathcal E^+(\mathfrak c)\mathcal E^-(\mathfrak c)\\
 &\quad{}\cdot L_{\mathfrak p}^2\,
 e_{\mathfrak p}(\pi,\chi)^{2-n_{\mathfrak p}}
 \begin{cases}
 \alpha_{\mathfrak p}^2 q_{\mathfrak p}^{-2}& s=0,\\
 q_{\mathfrak p}^{-s}&s>0.
 \end{cases}
\end{aligned}
\end{equation}
\end{thm}
\begin{proof}
Write $P_v=\mathcal P(\varsigma_v^{(n)},\varphi_v,\chi_v)$ and
$\mathcal B_\pi=\pair{\varphi_{\pi'}}{\pi'(\tau^{\mathfrak n_B})
 \varphi_{\pi'}}_G$. We first separate the archimedean contribution.
At $\sigma$ put $r=(k_\sigma-2)/2$. The basis of \S3.2 satisfies
$\rho_{k,\sigma}(J)\mathbf v_{m_\sigma}
=(-1)^r\sigma(\beta)^{m_\sigma}\mathbf v_{-m_\sigma}$.
Thus the two factors $\sigma(\delta)^{-r}$ in the pairing of
\eqref{eq:newform1} give $\sigma(\delta)^{2-k_\sigma}$, and the
powers of $\sigma(\beta)$ cancel. Schur orthogonality and the
Tamagawa volume $2$ of $G/Z$ give
\[
 \frac{\mathcal B_\pi}{\pair{f_{\pi'}}{f_{\pi'}}_R}
 =\frac2{m_R}\,
 \frac{\pair{\mathbf v_m^*}{\rho_{k,\infty}(J)\mathbf v_m^*}_{k-2}}
 {\prod_{\sigma}(k_\sigma-1)}
 =\frac{2(-1)^m\delta^{2-k}}{m_R}
  \frac{\Gamma_\Sigma(k/2+m)\Gamma_\Sigma(k/2-m)}{\Gamma_\Sigma(k)}.
\]
Since $\mathbf v_{m_\sigma}$ transforms by $\chi_\sigma^{-1}$,
the integrand after multiplication by $\chi_\sigma$ is constant.
The volume of $\mathbf{C}^\times/\R^\times$ is $2$, so
\[
 P_\sigma=\frac{\Gamma(k_\sigma)}
 {\pi\Gamma(k_\sigma/2+m_\sigma)\Gamma(k_\sigma/2-m_\sigma)}.
\]
Consequently \propref{P:Waldspurger} gives the product identity
\begin{equation}\label{eq:finite-special}
 \frac{\mathcal P(\varsigma^{(n)},\varphi_{\pi'}^\dagger,\chi)^2}
      {\pair{f_{\pi'}}{f_{\pi'}}_R}
 =\frac{\zeta_F(2)(-1)^m\delta^{2-k}}{\pi^d m_R L(1,\Ad\pi)}
 L(\tfrac12,\pi_K\otimes\chi)\prod_{v<\infty}P_v .
\end{equation}

We compute the finite product after dividing $P_v$ by $t_v$.
At a split place $v\nmid\mathfrak p\mathfrak n^+$,
\propref{P:toricsplit} and \lmref{P:split-integral} below give
\[
 \frac{P_v}{t_v}=
 \begin{cases}
 \chi_w(A_v/B_v)&v\nmid\mathfrak c^+,\\
 q_v^{-c_v}(1-q_v^{-1})^{-2}&v\mid\mathfrak c^+ .
 \end{cases}
\]
In the second line the matrix $s_v$ of \S3.1 makes the two
off-diagonal entries of $s_v^{-1}i_v(J)s_v$ equal. Hence the product
of these two cases is precisely $\xi_J(\chi)\mathcal E^+(\mathfrak c)$.

Away from $\mathfrak p\mathfrak n_b^-$, the non-split places give,
by \propref{P:toricnonsplit1} and \propref{P:toricnonsplit2},
\[
 \mathcal E^-(\mathfrak c)\,2^{r_1}
 \prod_{v\mid\mathfrak n_c^-}\frac{1+q_v^{-1}}{\epsilon(\pi_v)} .
\]
For $v\mid\mathfrak n_b^-$ the character of the one-dimensional
representation $\pi_v'$ cancels $\chi_v$ on the torus by
\eqref{ST}. The quotient of the valuation groups has order one at
an inert place and two at a ramified place. Substitution in \S4.4
gives $P_v/t_v=(1-q_v^{-1})$ times this order. These places therefore
contribute $2^{r_0}\prod_{v\mid\mathfrak n_b^-}(1-q_v^{-1})$.

For clarity put $b_v=\lVert\varphi_\pi\rVert_v$,
$e_v=\ord_v\mathfrak n$ and $S=\{v:v\mid\mathfrak p\mathfrak n^+\}$.
By \propref{P:Ladjoint},
\[
 \frac{L(1,\Ad\pi)}{\lVert\varphi_\pi\rVert_{\Gamma_0(\mathfrak n)}}
 =\frac{2^{\kappa+d-1}\sqrt{D_F}}{\rmN\mathfrak n}
  \prod_{v\in S}
   \frac{\epsilon(\pi_v)h_v}
    {b_v(1+q_v^{-1})^{\mathbb I_{e_v>0}}}.
\]
When $e_{\mathfrak p}=0$ the extra quotient is one by
\lmref{L:localnorm}. The factors $h_v/b_v$ cancel those in
\propref{P:toricp1} and \propref{P:toricp} after division by $t_v$.
The remaining level factors give $H_R$. Using
$\prod_{v<\infty}t_v=\sqrt{D_F/D_K}$ in \eqref{eq:finite-special}
now gives \eqref{eq:special-value}.
\end{proof}

\subsection{Ramified characters at split places}\label{S:split-local}
Fix $v=w\bar w\mid\mathfrak c^+$ and write
$\chi_v=(\eta,\eta^{-1})$, with $\eta=\chi_w$ of conductor
$\varpi^c\mathcal O$, $c>0$. We use the coordinates of
\eqref{eq:split-Gross-point}. Put $q=\rmN v$, $z=\varpi^{-c}$ and
\[
 R_c=\mathcal O/\varpi^c\mathcal O,\qquad
 H_c=R_c^\times,\qquad M_c=\#H_c=q^{c-1}(q-1).
\]
By \S4.1, $v\nmid\mathfrak n$ and $\pi_v$ is spherical.
Let $\psi^0$ have conductor $\mathcal O$ and let $W^0$ be the spherical
vector in $\mathcal W(\pi_v,\psi^0)$ normalized by $W^0(1)=1$.
For a character $\xi$ of conductor $\varpi^c\mathcal O$, let
$\tau(\xi)=\sum_{u\in H_c}\xi(u)\psi^0(uz)$ and set
\[
 S_\xi=\sum_{u\in H_c}\xi(u)\pi_v(n(uz)),\qquad
 D=1-\frac1q\sum_{b\bmod\varpi}\pi_v(n(b/\varpi)).
\]

The operators act on $n(\mathcal O)$-fixed vectors, so the choice
of representatives is immaterial. Their action in the Kirillov model is related to the toric vector of \cite[\S3.6.2]{Hsieh:VBDP}.

\begin{prop}\label{P:split-Kirillov}
For $a\in F_v^\times$ one has
\begin{align*}
 (DW^0)(d(a))&=\mathbb I_{\mathcal O^\times}(a),\\
 (S_\eta W^0)(d(a))&=(S_\eta DW^0)(d(a))
 =\tau(\eta)\mathbb I_{\mathcal O^\times}(a)\eta^{-1}(a).
\end{align*}
Moreover, $\tau(\eta)\tau(\eta^{-1})=\eta(-1)q^c$.
\end{prop}
\begin{proof}
For $x\in\mathcal O$, right invariance gives
$W^0(d(a))=\psi^0(ax)W^0(d(a))$. Thus $W^0(d(a))$ vanishes outside
$\mathcal O$ and equals $1$ on $\mathcal O^\times$ by sphericity. For $a\in\mathcal O$, the average of
$\psi^0(ab/\varpi)$ over $b\bmod\varpi$ is the characteristic function
of $\varpi\mathcal O$. This proves the first assertion.

Extend $\eta|_{H_c}$ by zero to $R_c$. Its finite Fourier transform is
\begin{equation}\label{eq:split-Fourier}
 \sum_{u\in H_c}\eta(u)\psi^0(auz)
 =\begin{cases}
   \eta^{-1}(a)\tau(\eta)& a\in H_c,\\
   0 & a\notin H_c .
  \end{cases}
\end{equation}
For a unit $a$, change variables by $u\mapsto a^{-1}u$. Otherwise,
primitivity gives $h\in H_c$ with $\eta(h)\ne1$ and
$h\equiv1\bmod\varpi^{c-1}$. Multiplication by $h$ fixes the additive
character in the sum, proving the vanishing. The second assertion now
follows from $d(a)n(x)=n(ax)d(a)$. Applying the Fourier transform
twice gives $q^c$ times reflection and proves the Gauss sum identity.
\end{proof}

\pagebreak[3]
Write $d_0^\times a$ for the measure giving $\mathcal O^\times$
volume one. The measure of \S2.2 on the split torus is
$h_v\,d_0^\times a$, where $h_v=(\rmN\mathcal D_{F_v})^{-1/2}$.
We compute the local factor with the pairing and Mellin integral
\[
 b_0(W_1,W_2)=\int_{F_v^\times}W_1(d(a))W_2(d(-a))\,d_0^\times a,
 \qquad Z_\xi(W)=\int_{F_v^\times}W(d(a))\xi(a)\,d_0^\times a .
\]

\begin{lm}\label{P:split-integral}
For $v\mid\mathfrak c^+$ and $\varsigma_v$ as in
\eqref{eq:split-Gross-point}, one has
\begin{equation}\label{eq:split-integral}
 \mathcal P(\varsigma_v,\varphi_v,\chi_v)
 =h_v\frac{q^c}{M_c^2}
 =h_v q^{-c}L(1,\tau_{K_v/F_v})^2 .
\end{equation}
\end{lm}
\begin{proof}
Put $W_c=\pi_v(g_c)W^0$. In the pairing of \S4.4 we may translate
both arguments by $s_v^{-1}$. The second argument then corresponds
to $\pi_v(j)W_c$, since the central character is trivial. In fact
$\pi_v(j)W_c=W_c$, as
\[
 g_c^{-1}jg_c=\begin{pmatrix}-1&0\\ \varpi^c&1\end{pmatrix}
 \in\GL_2(\mathcal O).
\]
Expanding $b_0$ and substituting $x=at$ gives
\begin{align*}
 I&=\int_{F_v^\times}b_0(\pi_v(d(t))W_c,W_c)\eta(t)\,d_0^\times t\\
  &= Z_\eta(W_c)\int_{F_v^\times}W_c(d(-a))\eta^{-1}(a)\,d_0^\times a
   =\eta(-1)Z_\eta(W_c)Z_{\eta^{-1}}(W_c).
\end{align*}
For $\xi=\eta$ or $\eta^{-1}$ the change of variable $x=a\varpi^c$
yields
\begin{equation}\label{eq:split-Mellin}
 Z_\xi(W_c)=\xi(\varpi^c)^{-1}
 \int_{F_v^\times}W^0(d(x))\psi^0(xz)\xi(x)\,d_0^\times x
 =\xi(\varpi^c)^{-1}\frac{\tau(\xi)}{M_c}.
\end{equation}
Indeed, $W^0(d(x))$ is constant on each valuation shell.
The shells of positive valuation contribute zero by
\eqref{eq:split-Fourier}. On the unit shell each coset modulo
$1+\varpi^c\mathcal O$ has measure $M_c^{-1}$.
Thus \propref{P:split-Kirillov} gives $I=q^c/M_c^2$.

Both twists of $\pi_v$ by $\eta^{\pm1}$ have trivial local $L$-factor.
Also $\tau_v^{\mathfrak n_B}=1$, and \lmref{L:localnorm} gives
\[
 b_0(W^0,W^0)=\frac{\zeta_{F_v}(1)L(1,\Ad\pi_v)}{\zeta_{F_v}(2)}
\]
with our choice of measure. This cancels the normalizing factor in
\S4.4, since $L(1,\tau_{K_v/F_v})=\zeta_{F_v}(1)$. Restoring the
torus measure gives $h_v I$, as asserted.
\end{proof}

\begin{remark}
The vector $W_\eta=\tau(\eta)^{-1}S_\eta W^0$ has Kirillov function
$\mathbb I_{\mathcal O^\times}\eta^{-1}$ and $Z_\eta(W_\eta)=1$.
By \eqref{eq:split-Mellin} the value of this same functional on $W_c$
is $\eta(\varpi^c)^{-1}\tau(\eta)/M_c$.
The hypothesis $(\mathfrak c,\mathfrak n^+)=1$ enters here through
sphericity and the two trivial local $L$-factors.
\end{remark}

\section{Theta elements and $p$-adic $L$-functions}

\subsection{$\lambda$-adic modular forms}
Let $\ell\nmid \mathfrak{n}_{b}^{-}$ be a prime. Recall that we have fixed an embedding $\iota_{\ell}:\overline{\Q}\rightarrow \mathbf{C}_{\ell}$. Let $\lambda$ be the prime of $\overline{\Q}$ induced by $\iota_{\ell}$. Let $\mathcal{O}_{\lambda}\subset \mathbf{C}_{\ell}$ be the completion of the ring of integers of $\overline{\Q}$ with respect to $\lambda$. Let $A$ be a $\mathcal{O}_{\lambda}$-algebra. Let $\{\mathfrak{l}_{\sigma}\}_{\sigma\in \Sigma}$ be the set of primes in $F$  lying above $\ell$. Then $\Sigma$ induces a set of primes $\{\lambda_{\sigma}\}_{\sigma\in \Sigma}$ in $K$ lying above $\ell$. For $b\in B^{\times}$, we write $\rho_{k}(b):=\otimes \rho_{k_{\sigma}}(b_{\mathfrak{l}})$.
For an open compact subgroup $U\subset \widehat{R}^{\times}$, we define the space of \emph{$\lambda$-adic modular forms} of weight $k=\sum k_{\sigma}\in \Z[\Sigma]$ and level $U$ by
\begin{align*}
\mathcal{M}_{k}(U,A)=\{\widehat{f}:\widehat{B}^{\times}\rightarrow L_{k-2}(A)=\otimes_{\sigma} L_{k_{\sigma}-2}(A)\mid  \widehat{f}(\alpha g u)=&\rho_{k}(u^{-1})\widehat{f}(g),\\
&\ \alpha\in B^{\times},\ u\in U\widehat{F}^{\times}\}.
\end{align*}
We write $\mathcal{M}_{k}(\mathfrak{n}_{B},A)=\mathcal{M}_{k}(\widehat{R}^{\times},A)$.
We write $i_{K_{\sigma}}:B\hookrightarrow M_{2}(\mathbf{C}_{\ell})$ be the composition $i_{K_{\sigma}}=\iota_{\ell}\circ i_{\sigma}$ defined in \eqref{eq:BtoM2}. Define $\rho_{k_{\sigma},\ell}:B_{\mathfrak{l}_{\sigma}}^{\times}\rightarrow \Aut L_{k_{\sigma}-2}(\mathbf{C}_{\ell})$ by
\begin{equation}
\rho_{k_{\sigma},\ell}(g):=\rho_{k_{\sigma}}(i_{K_{\sigma}}(g)).
\end{equation}
We put $\rho_{k,\ell}=\otimes_{\sigma} \rho_{k_{\sigma},\ell}$.
By definition, $\rho_{k_{\sigma},\ell}$ is compatible with $\rho_{\sigma}$ in the sense that
$\rho_{k_{\sigma},\ell}(g)=\rho_{\sigma}(g)$ for every $g\in B^{\times}$, and one checks that
\[\rho_{k_{\sigma},\ell}(g)=\rho_{k_{\sigma}}(\gamma_{\mathfrak{L}_{\sigma}} i_{\mathfrak{l}_{\sigma}}(g)\gamma_{\mathfrak{L}_{\sigma}}^{-1}),\ \gamma_{\mathfrak{L}_{\sigma}}=\left(
                                                                         \begin{array}{cc}
                                                                           \sqrt{\beta} & -\sqrt{\beta}\overline{\theta_v}\\
                                                                          -1  & \theta_v \\
                                                                         \end{array}
                                                                       \right)\in \GL_{2}(K_{\mathfrak{L}_{\sigma}}).
\]
Here $v=\mathfrak l_\sigma$ and $i_{\mathfrak{l}_{\sigma}}:B_{\mathfrak{l}_{\sigma}}\simeq M_{2}(F_{\mathfrak{l}_{\sigma}})$ is the isomorphism fixed in \eqref{eq:BtoM2local}. If $A=A[\frac{1}{\ell}]$, there is an isomorphism:
\[\mathbf{M}_{k}(\mathfrak{n}_{B},A)\rightarrow \mathcal{M}_{k}(\mathfrak{n}_{B},A),\ f\mapsto \widehat{f}(g):=\rho_{k}(\gamma_{\mathfrak{L}}^{-1})\rho_{k,\ell}(g_{\mathfrak{l}}^{-1})f(g).\]
We call $\widehat{f}$ the $\ell$-$adic$ $avatar$ of $f\in \mathbf{M}_{k}(\mathfrak{n}_{B},A)$.

Let $\Q(\pi)$ be the Hecke field of $\pi$. In other words, $\Q(\pi)$ is the finite extension of $\Q$ generated by Fourier coefficients of the newform $f_{\pi}$. Let $\mathcal{O}_{\pi,\ell}\subset \mathbf{C}_{\ell}$ be the completion of the ring of integers of $\Q(\pi)$ with respect to $\lambda$. The $\mathcal{O}_{\pi,\ell}$-module $\mathcal{M}_{k}(\mathfrak{n}_{B},\mathcal{O}_{\pi,\ell})[\pi'_{f}]:=\mathcal{M}_{k}(\mathfrak{n}_{B},\mathcal{O}_{\pi,\ell})\cap \mathcal{M}_{k}(\mathfrak{n}_{B},\mathbf{C}_{\ell})[\pi'_{f}]$ has rank one. We say $f_{\pi'}\in \mathcal{M}_{k}(\mathfrak{n}_{B},\mathbf{C})[\pi'_{f}]$ is $\ell$-$normalized$ if its $\ell$-adic avatar $\widehat{f}_{\pi'}$ is a generator of $\mathcal{M}_{k}(\mathfrak{n}_{B},\mathcal{O}_{\pi,\ell})[\pi'_{f}]$ over $\mathcal{O}_{\pi,\ell}$. This is equivalent to the following condition:
\[\widehat{f}_{\pi'}(g_{0})\not\equiv 0 \pmod{\lambda}\hbox{ for some $g_{0}\in G(\A_{f})$}.\]

\subsection{Theta elements}
Write $\mathfrak f_n=\mathfrak p^n\mathfrak c$ and let
\[
 G_n=\mathcal G_{\mathfrak f_n}
 =K^\times\widehat F^\times\bksl\widehat K^\times/
    \widehat{\mathcal O}_{\mathfrak f_n}^\times,\qquad
 E_n=(K^\times\cap\widehat F^\times
       \widehat{\mathcal O}_{\mathfrak f_n}^\times)/F^\times,\quad
 e_n=\#E_n.
\]
We use geometric reciprocity to identify $G_n$ with the relative
ring class group and denote the class of $a$ by $[a]_n$.
The stabilizer $E_n$ embeds into the roots of unity of $K$ by
$a\mapsto a/\bar a$. Indeed this quotient is a unit of absolute
value one at every archimedean place. It is congruent to $1$ modulo
$\mathfrak p^n\mathcal O_{K_{\mathfrak p}}$, so $e_n=1$ for all
sufficiently large $n$.

\begin{defn}
Choose representatives $a$ of $G_n$. The theta element of weight $m$
associated to the stabilized form of \eqref{eq:newform} is
\[
 \Theta_n^{[m]}(f_{\pi'}^\dagger)
 =\alpha_{\mathfrak p}^{-n}\sum_{[a]_n\in G_n}
   \varphi_{\pi'}^{[m]\dagger}(x_n(a))
    \iota_p^{-1}\bigl((\bar a_p/a_p)^m\bigr)[a]_n .
\]
\end{defn}
At weight zero this is independent of the representatives by
\eqref{eq:invariant}. For general $m$ we use the same representatives
in the coefficient and in the evaluation at the $p$-adic avatar
$\widehat\chi(a)=\chi(a)(a_p/\bar a_p)^m$. If $\chi$ has conductor
$\mathfrak p^s\mathfrak c$ and $n\ge n_0=\max\{1,s\}$, this gives
\begin{equation}\label{eq:chi-sum}
 T_n(\chi):=\widehat\chi(\Theta_n^{[m]}(f_{\pi'}^\dagger))
 =\alpha_{\mathfrak p}^{-n}\sum_{[a]_n\in G_n}
    \varphi_{\pi'}^{[m]\dagger}(x_n(a))\chi(a).
\end{equation}
The right side is independent of the representatives. In particular
this notation does not require the avatar itself to factor through $G_n$.

\begin{lm}\label{L:nprimeton}
For $n\ge n_0$ one has $T_{n+1}(\chi)/e_{n+1}=T_n(\chi)/e_n$.
At weight zero the natural projection sends
$\Theta_{n+1}^{[0]}(f_{\pi'}^\dagger)$ to $\Theta_n^{[0]}(f_{\pi'}^\dagger)$
for all sufficiently large $n$.
\end{lm}
\begin{proof}
Write $\varpi=\varpi_{\mathfrak p}$. The local order units at levels
$n$ and $n+1$ have quotient of order $q_{\mathfrak p}$, represented
by $1-\varpi^n b\theta_{\mathfrak p}$ for $b\bmod\varpi$.
By the matrices of \S3.1 these translates at level $n+1$ give the
right cosets $n(b)d(\varpi)$ at level $n$, modulo the Iwahori subgroup.
Every fibre of $G_{n+1}\to G_n$ is thus counted $e_n/e_{n+1}$
times, and $\chi$ is trivial on these local units. Applying the
$U_{\mathfrak p}$-eigenvalue relation in each fibre gives both
assertions, since $e_n=e_{n+1}=1$ eventually.
\end{proof}

Write $L(f/K,\chi,k_{mx}/2)$ for the finite part of
$L(\tfrac12,\pi_K\otimes\chi)$. With the gamma factors of \S2.2,
\[
 L(\tfrac12,\pi_K\otimes\chi)
 =2^{2d-\kappa}\pi^{-\kappa}\Gamma_\Sigma(k/2+m)
  \Gamma_\Sigma(k/2-m)L(f/K,\chi,k_{mx}/2).
\]
Define the period and the constant
\begin{align}
 \Omega_{\pi,\mathfrak n_b^-}
 &=\frac{4^\kappa\pi^\kappa\lVert\varphi_\pi\rVert_{\Gamma_0(\mathfrak n)}}
 {2\pair{f_{\pi'}}{f_{\pi'}}_R},\label{eq:period}\\
 C_{R,m}&=2^{r_0+r_1}(-1)^m\delta^{2-k}A_R
 \frac{\sqrt{D_K}}{D_F^{3/2}}.\label{eq:CM-constant}
\end{align}
The mass in $A_R$ is that of the quotient by the centre in \S4.8.

\begin{prop}\label{P:evaluationchi}
Under the hypotheses of \thmref{T:toricp}, for $n\ge n_0$ one has
\begin{equation}\label{eq:theta-interpolation}
\begin{aligned}
 \left(\frac{T_n(\chi)}{e_n}\right)^2
 &=\Gamma_\Sigma(k/2+m)\Gamma_\Sigma(k/2-m)
 \frac{L(f/K,\chi,k_{mx}/2)}{\Omega_{\pi,\mathfrak n_b^-}}\\
 &\quad{}\cdot C_{R,m}\,\xi_J(\chi)\chi(\mathfrak N^+)
   \prod_{v\mid\mathfrak p\mathfrak n_c^-}\epsilon(\pi_v)\\
 &\quad{}\cdot\rmN(\mathfrak c^+)\rmN(\mathfrak c^-)
   \alpha_{\mathfrak p}^{-2s}q_{\mathfrak p}^s
   e_{\mathfrak p}(\pi,\chi)^{2-n_{\mathfrak p}} .
\end{aligned}
\end{equation}
\end{prop}
\begin{proof}
By \lmref{L:nprimeton} it suffices to take $n=n_0$.
Let $V_n$ be the volume of the image of
$K_\infty^\times\widehat{\mathcal O}_{\mathfrak f_n}^\times$
in $K^\times\A_F^\times\bksl\A_K^\times$. Decomposition into cosets
and \eqref{eq:invariant} give
\[
 \mathcal P(\varsigma^{(n)},\varphi_{\pi'}^\dagger,\chi)
 =V_n\alpha_{\mathfrak p}^n T_n(\chi),\qquad
 e_n V_n=2^d\sqrt{\frac{D_F}{D_K}}\,
   \frac{\prod_{v\mid\mathfrak p\mathfrak c} L_v}
        {\rmN(\mathfrak p^n\mathfrak c)} .
\]
Indeed the local relative volume for an order of exponent $a>0$ is
$q_v^{-a}L_v$. For split $v$ this is the reciprocal of
$q_v^{a-1}(q_v-1)$ by \eqref{eq:split-conjugation}. In the inert
and ramified cases the corresponding indices are
$q_v^{a-1}(q_v+1)$ and $q_v^a$. The global image has stabilizer $E_n$.

On dividing \eqref{eq:special-value} by
$\alpha_{\mathfrak p}^{2n}(e_n V_n)^2$ the two parts of the tame
conductor contribute
\[
 \prod_{v\mid\mathfrak c^\pm}
 \frac{q_v^{-c_v}L_v^2}{(q_v^{-c_v}L_v)^2}
 =\rmN(\mathfrak c^\pm).
\]
At $\mathfrak p$ the remaining factor apart from the multiplier is
$1$ if $s=0$ and $\alpha_{\mathfrak p}^{-2s}q_{\mathfrak p}^s$
otherwise. Substitution of the archimedean factors and
\eqref{eq:period} gives \eqref{eq:theta-interpolation}.
\end{proof}

\subsection{$p$-adic $L$-functions}
Let $I_{\mathfrak p}$ consist of the embeddings inducing $\mathfrak p$.
We work over a finite extension of the coefficient field containing
all the local data and write $\mathcal O$ for its ring of integers.
For $\sigma\in I_{\mathfrak p}$ put $r_\sigma=(k_\sigma-2)/2$ and
$\delta_{\mathfrak p}=\theta_{\mathfrak p}-\bar\theta_{\mathfrak p}$.
Write
\[
 B_p=\prod_{\sigma\in I_{\mathfrak p}}\sigma_p(\varpi_{\mathfrak p})^{r_\sigma},
 \qquad
 D_{\mathfrak p}=\prod_{\sigma\in I_{\mathfrak p}}
             \sigma_p(\delta\delta_{\mathfrak p})^{r_\sigma}.
\]
Here $\sigma_p=\iota\circ\sigma$. For $\sigma\notin I_{\mathfrak p}$
over $v\mid p$ put
$w_\sigma=\rho_{k_\sigma}(\varsigma_v^{-1}\gamma_{\mathfrak L_\sigma}^{-1})
\mathbf v_0^*$, using the local component of \eqref{eq:newform1}.
Choose a scalar $D'$ making $w'=D'\bigotimes_{\sigma\notin I_{\mathfrak p}}
w_\sigma$ primitive in the standard lattice. For an empty tensor
take $D'=1$. Put $D_p=D'D_{\mathfrak p}$ and
$w=w'\otimes\bigotimes_{\sigma\in I_{\mathfrak p}} X_\sigma^{k_\sigma-2}$.
For use in complex formulas transport the scalars back by $\iota^{-1}$.
Set
\begin{equation}\label{eq:p-period}
 \Omega_{\pi,\mathfrak n_b^-}^{(p)}=D_p^{-2}\Omega_{\pi,\mathfrak n_b^-}.
\end{equation}
This choice concerns integrality at $p$. At the primes of the tame
conductor the same Gross points are used throughout.

\begin{lm}\label{L:congrucnce}
Suppose $p>k_\sigma-2$ for every $\sigma$, $\widehat f$ is integral
and $m$ is supported on $I_{\mathfrak p}$. For $a\in\widehat K^\times$
one has
\[
 D_p B_p^n\Psi(\mathbf v_m^*\otimes f)(x_n(a))(\bar a_p/a_p)^m
 \equiv\pair{w}{\widehat f(x_n(a))}_{k-2}
 \pmod{\lambda^{b n}}
\]
for some positive integer $b$ independent of $a,n,m$, with $\lambda$
denoting the maximal ideal of $\mathcal O$. The left side is integral.
\end{lm}
\begin{proof}
The action of $a_v^{-1}$ cancels the weight character. By invariance
of the pairing this leaves the vector
$\rho_{k_\sigma}((\varsigma_v^{(n)})^{-1}
\gamma_{\mathfrak L_\sigma}^{-1})\mathbf v_{m_\sigma}^*$
at each $\sigma$ inducing $v$.
At $\mathfrak p$ write $\varsigma_{\mathfrak p}^{(n)}
=M d(\varpi_{\mathfrak p}^n)$ and put $\gamma=\gamma_{\mathfrak L_\sigma}$.
The first row of $M^{-1}\operatorname{adj}(\gamma)$ is
$\pm(1,\sqrt\beta)$ in both cases of \S3.1 and its determinant is
$\sqrt\beta\,\delta_{\mathfrak p}$. Its second row is integral.
Applying the polynomial action of \S3.2, the coefficient of
$X_\sigma^{2r_\sigma}$ is
$\sigma_p(\varpi_{\mathfrak p}^n\delta\delta_{\mathfrak p})^{-r_\sigma}$.
After removing this coefficient every term containing $Y_\sigma$
is divisible by $\sigma_p(\varpi_{\mathfrak p})^n$ since $\sqrt\beta$
is a unit. Tensoring with $w'$ and using the integral pairing proves
the result, with $b=\min_{\sigma\in I_{\mathfrak p}}
\ord_\lambda(\sigma_p(\varpi_{\mathfrak p}))$.
\end{proof}

We impose the ordinary condition
\beqcd{ord}
 f_{\pi'}\text{ is }p\text{-normalized and }
 \alpha_{\mathfrak p}B_p\in\mathcal O^\times .
\eeqcd
\begin{cor}\label{C:congruence1}
Under \eqref{ord} and the weight bound of \lmref{L:congrucnce},
the coefficients of $D_p\Theta_n^{[m]}(f_{\pi'}^\dagger)$ are integral
and are congruent to those of $D_p\Theta_n^{[0]}(f_{\pi'}^\dagger)$
modulo $\lambda^{b(n-1)}$ for $n\ge2$ and $m$ supported on
$I_{\mathfrak p}$.
\end{cor}
\begin{proof}
Apply \lmref{L:congrucnce} to $f_{\pi'}$ at level $n$. If
$\mathfrak p\nmid\mathfrak n$, the second term in the stabilization
is evaluated at level $n-1$ up to a central scalar. Its normalization
differs from that at level $n-1$ by $\alpha_{\mathfrak p}^{-2}$,
which is integral by \eqref{ord}. The leading tensors agree for all
$m$ under consideration.
\end{proof}

Let $\mathcal{G}_{\infty}^{(\mathfrak{c})}:=\lim_{\leftarrow n}\mathcal{G}_{\mathfrak{p}^{n}\mathfrak{c}}$. Let $\Gamma^{-}\simeq \mathcal{O}_{\mathfrak{p}}$ be the maximal $\Z_{p}$-free quotient group of $\mathcal{G}_{\infty}^{(\mathfrak{c})}$ and let $\Delta^{(\mathfrak{c})}$ be the torsion subgroup of $\mathcal{G}_{\infty}^{(\mathfrak c)}$. We have an exact sequence
\[ \xymatrix{ 0 \ar[r] & \Delta^{(\mathfrak{c})} \ar[r] & \mathcal{G}_{\infty}^{(\mathfrak{c})} \ar[r] & \Gamma^{-} \ar[r] & 0.  }\]
For all sufficiently large $n$ the finite torsion group
$\Delta^{(\mathfrak c)}$ injects into $G_n$. Write
$\Gamma_n^-=G_n/\Delta^{(\mathfrak c)}$ at these levels.
The branch character $\chi_t$ of the introduction gives a map
$[a]_n\mapsto\chi_t(a)[\bar a]_n$ to $\mathcal O[\Gamma_n^-]$,
where $\bar a$ here denotes projection to $\Gamma_n^-$ and
$\mathcal O$ contains the values of $\chi_t$. Let
$\Theta_n(f_{\pi'}^\dagger,\chi_t)$ be the image of
$D_p\Theta_n^{[0]}(f_{\pi'}^\dagger)$. By \lmref{L:nprimeton} and
\corref{C:congruence1}, these elements define
\[
 \Theta_\infty(\pi,\chi_t)=
 \varprojlim_n\Theta_n(f_{\pi'}^\dagger,\chi_t)
 \in\mathcal O[[\Gamma^-]] .
\]
For a critical character of $\Gamma^-$ the algebraic weight is
supported on $I_{\mathfrak p}$, since the character is trivial on
the local units at the other primes above $p$.

\begin{thm}\label{T:thetaevalue}
Let $\widehat\nu\in\mathfrak X_p^{crit}$ have weight $(m,-m)$,
and let $\chi=\chi_t\nu$ have conductor $\mathfrak p^s\mathfrak c$.
Then $\widehat\nu(\Theta_\infty(\pi,\chi_t)^2)$ is the right side
of \eqref{eq:theta-interpolation}, with $\Omega_{\pi,\mathfrak n_b^-}$ replaced by $\Omega_{\pi,\mathfrak n_b^-}^{(p)}$.
\end{thm}
\begin{proof}
Fix $r>0$ and choose $n\ge\max\{1,s\}$ large enough that $e_n=1$,
$\widehat\nu$ modulo $\lambda^r$ factors through $\Gamma_n^-$ and
the congruence of \corref{C:congruence1} holds modulo $\lambda^r$.
Using the same representatives in \eqref{eq:chi-sum} we find
\[
 \widehat\nu(\Theta_\infty(\pi,\chi_t))
 \equiv D_p\widehat\chi(\Theta_n^{[0]}(f_{\pi'}^\dagger))
 \equiv D_p T_n(\chi)\pmod{\lambda^r}.
\]
By \lmref{L:nprimeton} the last value is constant at all sufficiently
large levels. Letting $r$ tend to infinity and applying
\propref{P:evaluationchi} proves the claim.
\end{proof}

\subsection{The local factor in the theta sum}
\begin{prop}\label{P:general-split-interpolation}
For $v\mid\mathfrak c^+$ let $M_v=q_v^{c_v-1}(q_v-1)$.
In passing from \eqref{eq:finite-special} to
\eqref{eq:theta-interpolation}, the contribution at $v$ relative
to the maximal-order volume and the measure factor $h_v$ is
\begin{equation}\label{eq:general-split-interpolation}
 M_v^2\frac{\mathcal P(\varsigma_v,\varphi_v,\chi_v)}{h_v}
 =q_v^{c_v}.
\end{equation}
In particular this contribution is a $\lambda$-adic unit if
$\ell\nmid q_v$, even when $\ell\mid q_v-1$.
\end{prop}
\begin{proof}
The index in \eqref{eq:split-conjugation} enters the square of the
inverse volume as $M_v^2$. By \lmref{P:split-integral} the other
factor is $q_v^{c_v}/M_v^2$. The cancellation takes place before
reduction modulo $\lambda$.
\end{proof}

\section{The non-vanishing of theta elements modulo $\ell$}
\subsection{Decomposition of the theta sum} We retain the notation of \S5 and assume that $f_{\pi'}$ is $\ell$-normalized. The purpose of this section is to study the non-vanishing of the theta elements
$\left\{\Theta_{n}(f_{\pi'}^{\dag},\chi_{t}) \right\}_{n}$ modulo $\lambda$. We have a diagram of exact sequences:
\[ \xymatrix{ 0 \ar[r] & \Delta^{(\mathfrak{c})} \ar[r] \ar[d]^{j} & \mathcal{G}_{\infty}^{(\mathfrak{c})} \ar[r] \ar[d]^{j} & \Gamma^{-} \ar[r] \ar[d]^{i} & 0.  \\
0 \ar[r] & \Delta^{(1)} \ar[r] & \mathcal{G}_{\infty}^{(1)} \ar[r] & \Gamma^{-} \ar[r] & 0,  }\]
where $j$ is the natural quotient map and $i$ is the identity map.
For $\ell=p$ use the normalization of \S5.3. When $\ell\ne p$
project the unscaled theta element of weight zero by the same
character map. Write $D=D_p$ in the first case and $D=1$ in the
second. Let $S_{\rm ram}$ be the places dividing $D_{K/F}$ other than
$\mathfrak p$. In $\Delta=\Delta^{(1)}$ the images of the local
uniformizers at $S_{\rm ram}$ generate an elementary abelian
$2$-group $\Delta^{\rm alg}$. Take $\mathcal D_0$ to consist of their
square-free products. These classes are distinct. Indeed, a relation
trivial at every level is represented by a global element whose
quotient by its conjugate is $1$ at $\mathfrak p$, hence by an
element of $F^\times$. Its valuation at any ramified place is even.

Choose lifts $\mathcal D_1$ of $\Delta/\Delta^{\rm alg}$ to
$\widehat K^\times$. For $n$ sufficiently large the two stabilizers
of \S5.2 for conductors $\mathfrak p^n$ and $\mathfrak f_n$ are
trivial, so
\[
 \ker j\simeq H_{\mathfrak c}
 =\widehat{\mathcal O}_K^\times/\widehat{\mathcal O}_{\mathfrak c}^\times
 =\prod_{v\mid\mathfrak c}
 \mathcal O_{K_v}^\times/\mathcal O_{\mathfrak c,v}^\times .
\]
Represent $u\in H_{\mathfrak c}$ by an idele supported on
$\mathfrak c$ and put $[t]_\varsigma=(\varsigma^{(n)})^{-1}t\varsigma^{(n)}$
for $t$ supported away from $\mathfrak p$. This element is independent
of $n$. For $\varphi=\varphi_{\pi'}^{[0]\dagger}$ define
\begin{equation}\label{eq:delta}
 F_1(g)=\sum_{u\in H_{\mathfrak c}}\chi_t(u)\varphi(g[u]_\varsigma),
 \qquad H(g)=\sum_{d\in\mathcal D_0}\chi_t(d)F_1(g[d]_\varsigma).
\end{equation}
Decomposing each fibre of $G_n\to\Gamma_n^-$ gives
\begin{equation}\label{eq:f1}
 \Theta_n(f_{\pi'}^\dagger,\chi_t)
 =D\alpha_{\mathfrak p}^{-n}
 \sum_{[a]\in\Gamma_n^-}\chi_t(a)
 \sum_{\tau\in\mathcal D_1}\chi_t(\tau)H(x_n(a\tau))[a].
\end{equation}
The factor $\chi_t(a)$ allows any lift of $[a]$. In particular the
term indexed by $[a]$ is unchanged when the lift is changed.

\subsection{Eisenstein functions I}

Let $A$ be a field. Let $U$ be a compact open subgroup of $\wh{B}^{\times}$. Denote by $\mathcal{M}_{2}(U,A)$ the set of functions $h:B^{\times}\bksl \wh{B}^{\times}\rightarrow A$ such that $h$ is invariant by $U$. Let $\mathcal{M}_{2}(A):=\lim_{\rightarrow U\subset \wh{B}^{\times}}\mathcal{M}_{2}(U,A)$ be the space of smooth $A$-valued functions on $B^{\times}\bksl \wh{B}^{\times}$. We write $\varrho:\wh{B}^{\times}\rightarrow \Aut \mathcal{M}_{2}(A)$ for the right translation of $\wh{B}^{\times}$.

\begin{defn}
Let $B^{1}=\{g\in B^{\times}\mid \rmN(g)=1\}$ be the algebraic group over $F$. Put
\[\mathcal{M}_{2}(A)_{\Eis}:=\{h\in \mathcal{M}_{2}(A)\mid \varrho(g_{1})h=h \hbox{ for all }g_{1}\in B^{1}(\A_{f})\}.\]
\end{defn}
It is clear that $\mathcal{M}_{2}(A)_{\Eis}$ is a $\wh{B}^{\times}$-invariant subspace of $\mathcal{M}_{2}(A)$. Let \[\mathcal{S}_{2}(A):=\mathcal{M}_{2}(A)/ \mathcal{M}_{2}(A)_{Eis}.\]
Let $\mathcal{S}_{2}(U,A)$ denote the image of $\mathcal{M}_{2}(U,A)$ in $\mathcal{S}_{2}(A)$.

A function $h\in \mathcal{M}_{2}(A)$ is called \emph{Eisenstein} if $h\in \mathcal{M}_{2}(A)_{\Eis}$. Equivalently, $h$ is Eisenstein if and only if $h(g)=h_{1}(\rmN(g))$ for some smooth function $h_{1}:F_{+}^{\times}\bksl \wh{F}^{\times}\rightarrow A$.

The next two lemmas are variants of Ihara's lemma. We follow \cite[Proposition 5.3]{Vatsal:nonvanishing} and \cite[Lemma 5.5]{Hsieh_Chida}.

\begin{lm}\label{L:noneis1}
Let $v\nmid \mathfrak{n}_{b}^{-}$ be a finite place. Let $t_{v}\in B_{v}^{\times}$ such that $\rmN(t_{v})=\varpi_{v}$. Let $\mathcal{R}'\in \End(\mathcal{M}_{2}(A))$ be the endomorphism defined by
\[\mathcal{R}'=1+\beta\cdot \varrho(t_{v})\ (\beta\in A).\]
Suppose that $U\supset R_{v}^{\times}:=(R\otimes_{\mathcal{O}_{F}}\mathcal{O}_{F_{v}})^{\times}=\GL_{2}(\mathcal{O}_{F_{v}})$. Then $\mathcal{R}':\mathcal{S}_{2}(U,A)\rightarrow \mathcal{S}_{2}(A)$ is injective.
\end{lm}

\begin{lm}\label{L:noneis2}
Let $v\nmid \mathfrak{n}_{b}^{-}$ be a finite place. Let $\beta_{1},\cdots, \beta_{s}\in A$ and let $\mathcal{R}\in \End(\mathcal{M}_{2}(A))$ be the endomorphism defined by
\[\mathcal{R}=1+\sum_{i=1}^{s}\beta_{i}\cdot \varrho(\left(
                                                       \begin{array}{cc}
                                                         \varpi_{v}^{-i} & 0 \\
                                                         0 & 1 \\
                                                       \end{array}
                                                     \right)
).\]
Then $\mathcal{R}:\mathcal{S}_{2}(U,A)\rightarrow \mathcal{S}_{2}(A)$ is injective.
\end{lm}

\begin{proof}
Put $V=\varrho(d(\varpi_v^{-1}))$ and write $\mathcal R=1-VQ(V)$.
If $\mathcal R f$ is Eisenstein, so is $f-V^m Q(V)^m f$ for every
$m\ge1$. Choose an open ideal $\mathfrak a$ such that $n(\mathfrak a)$
fixes $f$. Since $V^{-1}\varrho(n(x))V=\varrho(n(\varpi_v x))$,
$n(\mathfrak a)$ also fixes $Q(V)^m f$. Thus
$n(\varpi_v^{-m}\mathfrak a)$ fixes $V^m Q(V)^m f$ and hence $f$.
Letting $m$ increase shows that all upper unipotents fix $f$.
The open stabilizer of $f$ also contains a nontrivial lower unipotent.
Together these generate $\mathrm{SL}_2(F_v)$. Strong approximation
for $B^1$ away from $v$ now shows that $f$ is Eisenstein.
\end{proof}

\subsection{Local character sums}
All coefficient fields below may be enlarged to contain the character values. We first consider a non-split place $v\mid\mathfrak c^-$.
Write $\mathcal O=\mathcal O_{F_v}$, $\varpi=\varpi_v$,
$q=\rmN v$, $c=c_v$, $e=\ord_v\mathfrak n\in\{0,1\}$ and
$\sigma_v=\varsigma_v=d(\varpi^{e-c})$. Put
$H_v=\mathcal O_{K_v}^\times/\mathcal O_{\mathfrak c,v}^\times$.
Use the reduction of $\chi_{t,v}$ for the coefficients of
\[
 \mathcal R_{\chi_t,v}f
 =\sum_{t\in H_v}\chi_{t,v}(t)
    \varrho(\sigma_v^{-1}i_v(t)\sigma_v)f .
\]
The summands are well defined by the optimal embedding in \S3.1.

\begin{lm}\label{L:noneis3}
Suppose $A$ has characteristic $\ell\nmid q(q+1)$. Let
$f\in\mathcal M_2(A)$ be non-Eisenstein, fixed by $U_0(\varpi^e)$
and, if $e=1$, an eigenvector of the local Atkin--Lehner operator.
Then $\mathcal R_{\chi_t,v}f$ is non-Eisenstein. If $v$ is ramified
in $K$, the same holds for
\[
 \bigl(1+\chi_{t,v}(\theta_v)
       \varrho(\sigma_v^{-1}i_v(\theta_v)\sigma_v)\bigr)
       \mathcal R_{\chi_t,v}f .
\]
\end{lm}
\begin{proof}
Suppress $i_v$ and write
$\theta_v=\left(\begin{smallmatrix}T&-N\\1&0\end{smallmatrix}\right)$,
$l(y)=\left(\begin{smallmatrix}1&0\\y&1\end{smallmatrix}\right)$.
Translate the sums by $\sigma_v$ on the left. The classes with
$t_{11}$ a unit have unique representatives
$t_y=1+y(\theta_v-T)$ for $y\bmod\varpi^c$.
Indeed $t_y$ has first column $(1,y)^t$, and its determinant
$1-Ty+Ny^2$ is a unit since $v$ is non-split and $\theta_v$ is a
uniformizer in the ramified case. Direct multiplication gives
\[
 t_y\sigma_v=l(y)\sigma_v
 \begin{pmatrix}1&-Ny\varpi^{c-e}\\0&1-Ty+Ny^2\end{pmatrix}.
\]
Hence this part of either translated sum is
$\sum_y\chi_{t,v}(t_y)\varrho(l(y))\varrho(\sigma_v)f$.

Every other term has the form $\varrho(M\sigma_v)f$ up to a scalar,
with $M=t$ and $t_{11}\in\varpi\mathcal O$, or $M=\theta_v t$ at
a ramified place. For $z\in\varpi^{c-1}\mathcal O$ the matrix
$M^{-1}l(z)M$ is integral and its lower left entry is
$zM_{11}^2/\det M\in\varpi^c\mathcal O$. Indeed in the second case
the first row of $M$ is divisible by $\varpi$ and
$\ord_v\det M=1$. Conjugating by $\sigma_v$ now gives an element
of $U_0(\varpi^e)$. All these terms are therefore fixed by $l(z)$.

The function $y\mapsto\chi_{t,v}(t_y)$ modulo $\lambda$ is not
invariant under translation by $\varpi^{c-1}\mathcal O$. For $c>1$,
or for $c=1$ at a ramified place, the last unit quotient is an
additive group of order $q$, represented by the $t_y$ with
$y\in\varpi^{c-1}\mathcal O$. The character is nontrivial there by
its conductor and remains so since $\ell\nmid q$. In the remaining
case $H_v$ has order $q+1$ prime to $\ell$, and the $q$ classes
$t_y$ cannot all lie in the kernel of a nontrivial character.

Extend scalars to contain the additive characters of
$\mathcal O/\varpi^c\mathcal O$. Fourier inversion gives a primitive
character for which the corresponding Fourier coefficient is nonzero.
The associated projector for $l(\mathcal O)$ kills all terms outside
the displayed sum and annihilates every Eisenstein function. Thus if
either sum were Eisenstein, the projector would kill
$\varrho(\sigma_v)f$. The diagonal units fix this vector and permute
the primitive characters transitively, so every primitive projection
would vanish. It follows that $l(\varpi^{c-1}\mathcal O)$ fixes
$\varrho(\sigma_v)f$, or equivalently that $l(\varpi^{e-1}\mathcal O)$
fixes $f$. If $e=1$, this and Iwahori invariance give spherical
invariance. Conjugation by the Atkin--Lehner element then also gives
invariance under $l(\varpi^{-1}\mathcal O)$. In either case the
spherical subgroup and these lower unipotents generate a subgroup
containing $\mathrm{SL}_2(F_v)$ by the elementary matrix relations.
Strong approximation contradicts the hypothesis on $f$.
\end{proof}

We now take $v=w\bar w\mid\mathfrak c^+$ and use the notation of
\S\ref{S:split-local}. Let $A$ be a field of characteristic $\ell$
with $\ell\nmid q$. Denote by $\eta$ the restriction of $\chi_{t,w}$
to $\mathcal O^\times$, viewed as a primitive character of $H_c$.
After enlarging $A$ if necessary, let $\bar\eta$ denote its reduction.
We use $D$ and $S_{\bar\eta}$ with $\varrho$ in place of $\pi_v$.

\begin{lm}\label{L:split-average}
Let $f\in\mathcal M_2(A)$ be fixed by $n(\mathcal O)$ and
$d(\mathcal O^\times)$. Put
\begin{equation}\label{eq:split-R}
 \mathcal R_{\chi_t,v}f
  =\sum_{u\in H_c}\bar\eta(u)
       \varrho\bigl(n(-z)d(u)n(z)\bigr)f .
\end{equation}
Then $\mathcal R_{\chi_t,v}f$ is non-Eisenstein if and only if
$Df$ is non-Eisenstein. In particular, if $f$ is non-Eisenstein
with trivial central character at $v$, the sum is non-Eisenstein
in either of the following cases.
\begin{enumerate}
 \item $f$ is $\GL_2(\mathcal O)$-invariant and is a $T_v$-eigenvector.
 \item $f$ is $U_0(\varpi^r)$-invariant for some $r\ge1$ and is an
 eigenvector of $U_v=\sum_{b\bmod\varpi}\varrho(n(b)d(\varpi))$.
\end{enumerate}
\end{lm}
\begin{proof}
Represent the unit class $u$ by $(u,1)$ in the split torus.
By \eqref{eq:split-conjugation} its action is through
$n(-z)d(u)n(z)$. Since $d(u)n(z)=n(uz)d(u)$, we obtain
\[
 \mathcal R_{\chi_t,v}f=\varrho(n(-z))S_{\bar\eta}f .
\]
This identity also proves independence of the lifts of $u$.
The essential identities on $n(\mathcal O)$-fixed vectors are
\begin{equation}\label{eq:split-inverse}
 S_{\bar\eta}D=S_{\bar\eta},\qquad
 S_{\bar\eta^{-1}}S_{\bar\eta}=\bar\eta(-1)q^cD .
\end{equation}
To see this, work first in the group algebra of the additive group
of $R_c$ over a characteristic-zero valuation ring containing the
values of $\eta$ and of $x\mapsto\psi^0(xz)$, with residue
characteristic $\ell$. Write $[x]$ for its basis elements. At the
additive character $x\mapsto\psi^0(axz)$ the element
\[
 [0]-q^{-1}\sum_{b\bmod\varpi}[\varpi^{c-1}b]
\]
has value $\mathbb I_{H_c}(a)$. The value of
$\sum_{u\in H_c}\eta(u)[u]$ is given by \eqref{eq:split-Fourier}.
Multiplying the transforms and using \propref{P:split-Kirillov}
gives both identities by Fourier inversion. Its denominator $q^c$
is a unit. Reduce these group algebra identities and let $[x]$ act by
$\varrho(n(xz))$. This proves \eqref{eq:split-inverse} even if
$\bar\eta$ has smaller conductor. Since the Eisenstein subspace is
stable under translation, the two identities give the equivalence.

Finally put $V=\varrho(d(\varpi^{-1}))$. Direct multiplication gives
$Df=f-q^{-1}VU_v f$. In the first case $T_v f=U_v f+Vf$ by
triviality of the central character. If $b_v$ denotes the respective
Hecke eigenvalue, we obtain
\[
 Df=\begin{cases}
 (1-q^{-1}b_vV+q^{-1}V^2)f & \text{in the first case},\\
 (1-q^{-1}b_vV)f & \text{in the second case}.
 \end{cases}
\]
Both polynomials have constant term $1$, so \lmref{L:noneis2}
finishes the proof.
\end{proof}

Only the first case is needed for the conductor in \S4.1.
In particular, the split calculation imposes no restriction on
$q_v-1$ or $q_v+1$ modulo $\ell$.

\subsection{Uniform distribution of CM points}
We recall a crucial result in \cite{Vatsal_Cornut:Documenta}. Let $\overline{K}^{\times}$ be the closure of $K^{\times}$ in $\widehat{K}^{\times}$ and let $\overline{B}^{\times}$ be the closure of $B^{\times}$ in $\widehat{B}^{\times}$. Let $CM:=\overline{K}^{\times}\bksl \widehat{B}^{\times}$, $\mathcal{X}:=\overline{B}^{\times}\bksl \widehat{B}^{\times}$ and $\mathcal{Z}:=\overline{F}_{+}^{\times}\bksl \widehat{F}^{\times}$. The group $\widehat{B}^{\times}$ acts on these spaces by the right translation and $K^{\times}$ acts on CM and $\mathcal{Z}$ by the left multiplication.

Let Red : $CM \rightarrow \mathcal{X}$ be the natural quotient map and let $c:\mathcal{X}\rightarrow \mathcal{Z}$ be the map induced by reduced norm $N:B^{\times}\rightarrow F^{\times}$. For $g\in \wh{B}^{\times}$, let $[g]$ denote the image of $g$ in CM. Let $\mathcal{U}$ be an open compact subgroup of $\wh{B}^{\times}$. Put
\[\mathcal{X}(\mathcal{D}_{1},\mathcal{U})=\prod_{\tau\in \mathcal{D}_{1}}\mathcal{X}/\mathcal{U} \hbox{ and }\mathcal{Z}(\mathcal{D}_{1},\mathcal{U})=\prod_{\tau\in \mathcal{D}_{1}}\mathcal{Z}/\mathcal{U}.\]
Define
\[\hbox{Red}_{\mathcal{D}_{1}}:CM\rightarrow \mathcal{X}(\mathcal{D}_{1},\mathcal{U}), \ \ x\mapsto (\hbox{Red}(\tau\cdot x)\mathcal{U})_{\tau\in \mathcal{D}_{1}}\]
and \[c_{\mathcal{D}_{1}}:\mathcal{X}(\mathcal{D}_{1},\mathcal{U})\rightarrow \mathcal{Z}(\mathcal{D}_{1},\mathcal{U}), \ \ (x_{\tau})_{\tau\in \mathcal{D}_{1}}\mapsto (N(x_{\tau}))_{\tau\in \mathcal{D}_{1}}.\]

The following proposition is a special case of \cite[Corollary 2.10]{Vatsal_Cornut:Documenta}.

\begin{prop}\label{P:cornut}
Let $\mathcal{H}$ be a $B_{\mathfrak{p}}^{\times}$-orbit in $CM$ and let $\overline{\mathcal{H}}$ be the image of $\mathcal{H}$ in $CM/ \mathcal{U}$. Then for all but finitely many $x\in \overline{\mathcal{H}}$, we have
\[Red_{\mathcal{D}_{1}}(\wh{\mathcal{O}}_{K}^{\times}\cdot x)=c_{\mathcal{D}_{1}}^{-1}(\wh{\mathcal{O}}_{K}^{\times}\cdot \overline{x}),\]
where $\overline{x}=c_{\mathcal{D}_{1}}\circ Red_{\mathcal{D}_{1}}(x)$.
\end{prop}
\begin{proof}
We apply \cite[Definition 2.8 and Corollary 2.10]{Vatsal_Cornut:Documenta}.
The representatives in $\mathcal D_1$ are pairwise distinct modulo
$\mathfrak p$-rational classes. Indeed a torsion class in the
conductor-one tower with a representative trivial at $\mathfrak p$
has a power represented by a global element times a central idele
and local units away from $\mathfrak p$. The global element lies in
$F_{\mathfrak p}^\times$ locally and hence in $F^\times$. The two
valuations at each split place are therefore equal, and the inert
valuations are central. Only the ramified uniformizers away from
$\mathfrak p$ remain, giving precisely $\Delta^{\rm alg}$.
The components of $\varsigma^{(n)}$ at the split divisors of
$\mathfrak c$ are fixed as $n$ varies, so the same orbit statement
applies with the resulting compact open subgroup.

\end{proof}

Let $\rho_{\pi,\lambda}:\Gal(\overline{F}/F)\rightarrow \GL_{2}(\mathcal{O}_{\pi,\ell})$ be the Galois representation attached to $f_{\pi}$ and let $a_{v}$ be the trace of the Frobenius element at a place $v$.
Let $\mathbb{F}=\mathcal{O}_{\pi,\ell}/ \lambda$. Let $\overline{\rho}_{\pi,\lambda}:\Gal(\overline{F}/F)\rightarrow \GL_{2}(\mathbb{F})$ be the residual representation. For our purpose, we define
\[\mathcal{M}_{2}^{\pi}(\mathcal{U},\mathbb{F}):=\left\{f\in \mathcal{M}_{2}(\mathcal{U},\mathbb{F})\mid (T_{v}-a_{v})f=0 \hbox{ for almost all\ } v\nmid \mathfrak{pcn}D_{K/F}  \right\}.\]

\begin{lm}\label{L:noneis6}
Suppose that the residual Galois representation $\overline{\rho}_{\pi,\lambda}:\Gal(\overline{F}/F)\rightarrow \GL_{2}(\mathbb{F})$ is irreducible and $\ell> k_{\sigma}-2$ for all $\sigma\in \Sigma$. Let $f\in \mathcal{M}_{2}^{\pi}(U,\mathbb{F})$ be a nonzero function. Then $f$ is non-Eisenstein.
\end{lm}
\begin{proof}
Suppose that $f$ factors through the norm. Over an algebraic closure
take a common eigenvector for the norm translations in the span of
its translates. This is possible since they factor through a finite
abelian group. They commute with the Hecke operators, so the
eigenvalues $a_v$ are unchanged. If $\xi$ is the resulting character,
then $a_v=(q_v+1)\xi(\varpi_v)$ for almost all $v$. By class field
theory and Chebotarev, the residual semisimplification is the sum of
the character attached to $\xi$ and its cyclotomic twist, a
contradiction.

\end{proof}

We apply \propref{P:cornut} to the following linear combination.

\begin{cor}\label{C:cornut2}
Assume $\ell>2$ and $\ell>k_\sigma-2$ for all $\sigma$. Let $\{\beta_{\tau}\}_{\tau\in \mathcal{D}_{1}}$ be a sequence in $\mathbb{F}$ such that $\beta_{\tau_{1}}\in \mathbb{F}^{\times}$ for some $\tau_{1}$. Let $f\in \mathcal{M}_{2}^{\pi}(\mathcal{U},\mathbb{F})$ be a non-zero function. Suppose that
 \[\overline{\rho}_{\pi,\lambda}\mid_{\Gal(\overline{\Q}/ K)} \hbox{ is irreducible}.\]
Then there exists an integer $n_{0}$ such that for every $n>n_{0}$, we have
\[\sum_{\tau\in \mathcal{D}_{1}}\beta_{\tau}\cdot f(x_{n}(a\tau))\neq 0 \hbox{ for some }a\in \wh{K}^{\times}.\]
\end{cor}
\begin{proof}
Write $P_n=[\varsigma^{(n)}]$. These points lie in a single
$B_{\mathfrak p}^\times$-orbit and eventually leave every finite
subset of $CM/\mathcal U$ by their increasing local conductors.
Let $Z_{\mathcal U}=\mathcal Z/N(\mathcal U)$ and let $Y$ denote
the image of $N(\widehat K^\times)$ in $Z_{\mathcal U}$.
Choose a finite set of ideles representing $Y$.
Apply \propref{P:cornut} to every translate $a'\mathcal D_1$ by
these representatives and take a common bound on $n$.

By \lmref{L:noneis6} we can choose $y,z$ in the same norm fibre
with $f(y)\ne f(z)$. Suppose first that their common norm belongs
to $Yc(\mathrm{Red}(P_n))$. Choose $a'$ so that
$N(a'\tau_1)c(\mathrm{Red}(P_n))=c(y)$ in $Z_{\mathcal U}$.
Choose two tuples with entries $y,z$ respectively at $\tau_1$ and
the same entries at every other coordinate, in the norm fibre of
the translated tuple. By \propref{P:cornut} they are realized by
$a'a_1$ and $a'a_2$ for $a_i\in\widehat{\mathcal O}_K^\times$.
Subtracting the corresponding sums gives
$\beta_{\tau_1}(f(y)-f(z))\ne0$, as required.

Otherwise $Z_{\mathcal U}/Y$ has order two by class field theory.
For almost every inert place $v$ the $q_v+1$ representatives $g_j$
of the spherical Hecke correspondence have determinant $\varpi_v$
and take $y,z$ into the required norm class. If
$f(yg_j)\ne f(zg_j)$ for one of them, the first case applies.
If this never happens, then
$a_v(f(y)-f(z))=T_vf(y)-T_vf(z)=0$ for almost every inert $v$.
Thus the residual trace vanishes on the nontrivial coset of
$\Gal(\overline F/K)$ by Chebotarev. This contradicts the
irreducibility of the restriction by \lmref{L:galoisrepn} below,
applied to the finite quotient cut out by the representation and
$K/F$.

\end{proof}

We use the following form of \cite[Lemma 6.3]{Hsieh:VBDP}.
\begin{lm}\label{L:galoisrepn}
Let $\ell>2$ be a prime. Let $G$ be a finite group and $H\subset G$ an index two subgroup. Let $\rho:G\rightarrow \GL_{2}(\overline{\F}_{\ell})$ be an irreducible representation of $G$.
Let $\Tr=\Tr\rho:G\rightarrow \overline{\F}_{\ell}$ be the trace function. Assume that
\begin{enumerate}
  \item There exists an order two element $c\in G-H$,
  \item $\Tr(hc)=0$ for all $h\in H$.
\end{enumerate}
Then $\rho\mid_{H}$ is reducible.
\end{lm}
\begin{proof}
If the restriction were irreducible, Burnside's theorem would give
$\operatorname{span}\rho(H)=M_2(\overline{\F}_\ell)$.
The trace pairing would then imply $\rho(c)=0$, a contradiction.
\end{proof}

\subsection{The vanishing of $\mu$-invariants} For each positive integer $s$, define the open compact subgroup $\mathcal{I}_{1}(\varpi_{\mathfrak{p}}^{s})$ of $\wh{R}^{\times}$ by
\[\mathcal{I}_{1}(\varpi_{\mathfrak{p}}^{s}):=\left\{g\in \wh{R}^{\times}\mid g_{\mathfrak{p}}\equiv \left(
                                                                        \begin{array}{cc}
                                                                          1 & * \\
                                                                          0 & 1 \\
                                                                        \end{array}
                                                                      \right)\pmod{\varpi_{\mathfrak{p}}^{s}}
\right\}.\]
Let $\ell=p$ and use the coefficient ring of \S5.3. We follow the approach of Vatsal to study the $\mu$-invariant of $\Theta_{\infty}(\pi,\chi_{t})\in \mathcal{O}[[\Gamma^{-}]]$.

\begin{thm}\label{T:nonvanmodp}
Use the Gross points of \S3.1. In addition to \eqref{ST} and \eqref{ord}, we assume that
\begin{enumerate}
  \item the scalar function in \eqref{eq:nonvamu1} is nonzero modulo $\lambda$,
  \item $p>k_{\sigma}-2$ for all $\sigma\in\Sigma$, $p\nmid 2\rmN\mathfrak c$ and $p\nmid(q_{v}+1)$ for $v\mid \mathfrak c^-$,
  \item $\overline{\rho}_{\pi,\lambda}|_{\Gal(\overline F/K)}$ is absolutely irreducible.
\end{enumerate}
Then the Iwasawa $\mu$-invariant of $\Theta_{\infty}(\pi,\chi_{t})$ vanishes.
\end{thm}
\begin{proof}

With $w$ as in \S5.3 define
\begin{equation}\label{eq:nonvamu1}
 \mathbf f_{\mathfrak p}(g)=
 \pair{w}{\widehat f_{\pi'}(g)}_{k-2}\pmod{\lambda}.
\end{equation}
It is nonzero by hypothesis, so \lmref{L:noneis6} shows that it is
non-Eisenstein. It has the spherical or newvector invariance required
at the divisors of $\mathfrak c$ since $p\nmid\rmN\mathfrak c$.

Apply \eqref{eq:delta} to $\mathbf f_{\mathfrak p}$, writing
$\mathbf f_1$ and $\mathbf f_{\mathcal D_0}$ for the two successive
averages. At $v\mid\mathfrak c^-$ apply \lmref{L:noneis3}, and at
$v\mid\mathfrak c^+$ apply \lmref{L:split-average} in the spherical
case. The hypotheses at each remaining place are unchanged since
operators at distinct places commute. Thus $\mathbf f_1$ is
non-Eisenstein. Put $V=\varrho(d(\varpi_{\mathfrak p}^{-1}))$ and
\[
 \mathbf f_{\mathcal D_0}^\dagger=
 \begin{cases}
 (1-B_p\alpha_{\mathfrak p}^{-1}V)\mathbf f_{\mathcal D_0}
     &\mathfrak p\nmid\mathfrak n,\\
 \mathbf f_{\mathcal D_0}&\mathfrak p\mid\mathfrak n .
 \end{cases}
\]
By \lmref{L:congrucnce}, \eqref{eq:f1} and the stabilization formula,
the coefficient of $[a]$ modulo $\lambda$ at sufficiently large $n$
is
\[
 (\alpha_{\mathfrak p}B_p)^{-n}\chi_t(a)
 \sum_{\tau\in\mathcal D_1}\chi_t(\tau)
    \mathbf f_{\mathcal D_0}^\dagger(x_n(a\tau)).
\]
Indeed $x_n(a)d(\varpi_{\mathfrak p}^{-1})=x_{n-1}(a)$, which
accounts for the factor $B_p$ in the second term. The prefactor is
a unit by \eqref{ord}. By \lmref{L:noneis5} below the function in
the sum is non-Eisenstein, with the original Hecke eigenvalues away
from a finite set. Thus \corref{C:cornut2} gives a nonzero coefficient
for all sufficiently large $n$.
\end{proof}

\begin{remark}
Here is a sufficient condition for the scalar hypothesis. Suppose
that the places above $p$ other than $\mathfrak p$ are unramified
over $\Q_p$ and prime to $\mathfrak n$. At such a place $v$ the
residue embeddings are distinct Frobenius powers. The orbit of any
nonzero vector of the residual weight representation spans that
representation. Indeed, in a tensor of symmetric powers of degrees
$a_i=k_{\sigma_i}-2<p$, the coefficients of a unipotent translate
are polynomials in the residue parameter of degrees
$\sum_i j_i p^i$ with $0\le j_i\le a_i$. These exponents are distinct
and less than $q_v$. Interpolation therefore recovers the separate
unipotent actions on each factor. Using the upper and lower
unipotents gives all monomials, since the binomial coefficients in
each factor are units.

If \eqref{eq:nonvamu1} vanished identically, varying the components
at these places would force the joint coefficient of
$\bigotimes_{\sigma\in I_{\mathfrak p}} Y_\sigma^{k_\sigma-2}$
in $\widehat f_{\pi'}$ to vanish identically. On the integral
avatar, the summands of $B_p U_{\mathfrak p}$ act on the weight
factors by the substitutions
$(X,Y)\mapsto(\varpi_{\mathfrak p}X,bX+Y)$ in the respective
embeddings. Modulo $\lambda$ they depend only on this joint
coefficient. If $\mathfrak p\mid\mathfrak n$, this contradicts
\eqref{ord}. At spherical level the additional summand of
$B_pT_{\mathfrak p}$ depends on the joint $X$-coefficient, which
also vanishes by the Weyl element. The eigenvalue is
$B_p(\alpha_{\mathfrak p}+q_{\mathfrak p}/\alpha_{\mathfrak p})$,
a unit by \eqref{ord}. In both cases we contradict the normalization
of $f_{\pi'}$.
\end{remark}

\begin{lm}\label{L:noneis5}

For the averages in \eqref{eq:delta} applied to the non-Eisenstein
function $\mathbf f_{\mathfrak p}$, both $\mathbf f_{\mathcal D_0}$
and $\mathbf f_{\mathcal D_0}^\dagger$ are non-Eisenstein.
\end{lm}
\begin{proof}
The sum over $\mathcal D_0$ is the product, over $v\in S_{\rm ram}$,
of $1+\chi_{t,v}(\theta_v)\varrho([\theta_v]_\varsigma)$.
For $v\mid\mathfrak c^-$ combine this factor with the unit average
at $v$ before applying \lmref{L:noneis3}. For $v\mid\mathfrak n_b^-$
it acts by $2$ by \eqref{ST} and the one-dimensional local
representation. If $v\mid\mathfrak n_c^-$ and $v\nmid\mathfrak c$,
the conjugate of $\theta_v$ by the matrix of \S3.1 is
$\left(\begin{smallmatrix}0&-1\\N&T\end{smallmatrix}\right)$.
Here $\ord_v N=1$ and $T\in\varpi_v\mathcal O_{F_v}$, so it represents
the Atkin--Lehner coset. Again \eqref{ST} gives the scalar $2$.
In the other cases $v\nmid\mathfrak n\mathfrak c\mathfrak p$ and
\lmref{L:noneis1} applies, up to a diagonal unit in the choice of
uniformizer. The scalar $2$ is invertible. This proves the first
assertion, and \lmref{L:noneis2} gives the second.
\end{proof}

\subsection{The non-vanishing modulo $\ell$ with anticyclotomic twists}
For $\ell\ne p$ we use the Galois averaging argument of Sinnott \cite{Sinnott:W_Theorem}.

\begin{thm}\label{T:nonvanmodl}
In addition to \eqref{ST}, suppose that
\begin{enumerate}
  \item $[F_{\frakp}:\Qp]=1$,
  \item $\ell\nmid 2\rmN(\mathfrak n\mathfrak c)D_K$, $\ell>k_{\sigma}-2$ for all $\sigma\in \Sigma$,
  \item $\ell\nmid(q_{v}+1)$ for all $v\mid \mathfrak c^-$,
  \item $\overline{\rho}_{\pi,\lambda}|_{\Gal(\ol{F}/K)}$ is absolutely irreducible.
\end{enumerate}
Then there exists an integer $n_{0}$ such that
\[\nu(\Theta_{n}(f_{\pi'}^{\dag},\chi_{t}))\not\equiv 0\pmod{\lambda}\]
for all finite characters $\nu:\Gamma^{-}\rightarrow \mu_{p^{\infty}}$ of conductor $\mathfrak{p}^{n}$, $n>n_{0}$. Consequently, for all but finitely many $\nu:\Gamma^{-}\rightarrow \mu_{p^{\infty}}$, we have
\[\frac{L(f/K,\chi_{t}\nu,\frac{k_{mx}}{2})}{\Omega_{\pi,\mathfrak{n}^{-}_{b}}}\not\equiv 0\pmod{\lambda}.\]
\end{thm}
\begin{proof}
Since the characters are of finite order we take $m=0$. Put
\[
 w_\ell=\rho_k(\gamma_{\mathfrak L}^{-1})\mathbf v_0^*,\qquad
 F_\ell(g)=\pair{w_\ell}{\widehat f_{\pi'}^\dagger(g)}_{k-2}.
\]
The primes above $\ell$ are unramified and prime to the level and
the conductor. Thus $\gamma_{\mathfrak L}$ is integral and invertible,
$w_\ell$ is primitive and
$\varphi_{\pi'}^\dagger(x_n(a))=F_\ell(x_n(a))$.
The unipotent interpolation argument following \thmref{T:nonvanmodp}
at every $v\mid\ell$ shows that the translates of the reduction of
$w_\ell$ span the residual weight space. As the pairing is perfect
by the weight bound and $f_{\pi'}$ is $\ell$-normalized, the scalar
function before stabilization is nonzero modulo $\lambda$.
It is non-Eisenstein by \lmref{L:noneis6} and remains so after
stabilization by \lmref{L:noneis2}, since the central character is
trivial and $\alpha_{\mathfrak p}$ is a $\lambda$-adic unit.

Let $k_\ell$ be a finite residue field containing the reduced
coefficients of $F_\ell$, the values of $\chi_t$, the Hecke
eigenvalues and $\mu_p$ (also $\mu_4$ if $p=2$). We work over $k_\ell$ and suppress reduction
modulo $\lambda$ from the notation. Define
\begin{align*}
 F_1(g)&=\sum_{u\in\widehat{\mathcal O}_K^\times/
                      \widehat{\mathcal O}_{\mathfrak c}^\times}
 F_\ell(g(\varsigma^{(n)})^{-1}u\varsigma^{(n)})\chi_t(u),\\
 F_{\mathcal D_0}(g)&=\sum_{d\in\mathcal D_0}F_1(g[d]_\varsigma)\chi_t(d).
\end{align*}
The representatives $u$ may be taken to be supported on the divisors
of $\mathfrak c$, so the first function is independent of $n$.
As in the proof of \thmref{T:nonvanmodp}, apply \lmref{L:noneis3}
at the divisors of $\mathfrak c^-$ and \lmref{L:split-average} at
the divisors of $\mathfrak c^+$. This shows that $F_1$ is
non-Eisenstein. The argument of \lmref{L:noneis5} for the sum over
$\mathcal D_0$ gives the same conclusion for $F_{\mathcal D_0}$.
Write $H=F_{\mathcal D_0}$. This function is Iwahori invariant at
$\mathfrak p$ and $U_{\mathfrak p}H=\alpha_{\mathfrak p}H$.

Let $p^s$ be the order of the Sylow $p$-subgroup of $k_\ell^\times$.
For $\nu$ of conductor $\mathfrak p^n$ with $n$ sufficiently large,
put $k'=k_\ell(\nu)$, $d_\nu=[k':k_\ell]$ and
$C_n=\{\gamma\in\Gamma_n^-:\nu(\gamma)\in k_\ell^\times\}$.
By the choice of $k_\ell$, $d_\nu$ is a power of $p$.
The conjugates of a $p$-power root of unity $\zeta\in k'$ outside
$k_\ell$ form a coset of a nontrivial group of $p$-power roots of
unity. Thus
\[
 \Tr_{k'/k_\ell}(\zeta)=
 \begin{cases}d_\nu\zeta&\zeta\in k_\ell,\\0&\zeta\notin k_\ell.\end{cases}
\]

We describe the terms surviving this trace. Since
$F_{\mathfrak p}=\Q_p$, the group $\Gamma_n^-$ is cyclic and, for
$n$ sufficiently large, $C_n=\ker(\Gamma_n^-\to\Gamma_{n-s}^-)$.
Indeed the successive local unit quotients have order $p$ and $\nu$
is faithful on $\Gamma_n^-$. Put $\varpi=\varpi_{\mathfrak p}$ and
write $\theta_{\mathfrak p}$ for the local basis element of \S3.
For $n>2s$ sufficiently large, the elements
$u_y=1-\varpi^{n-s}y\theta_{\mathfrak p}$, supported at $\mathfrak p$,
represent $C_n$ as $y$ runs through $\Z/p^s\Z$. Multiplication of
these representatives corresponds to addition modulo $p^s$.
In both choices of $\varsigma_{\mathfrak p}^{(n)}$ in \S3.1 one has
\[
 (\varsigma_{\mathfrak p}^{(n)})^{-1}i_{\mathfrak p}(u_y)
       \varsigma_{\mathfrak p}^{(n)}
 \in n(y/\varpi^s)\mathcal I_{\mathfrak p}.
\]
Indeed, before conjugation by $d(\varpi^n)$ the upper right entry
of the matrix for $\theta_{\mathfrak p}$ is $-1$. After conjugation
the diagonal entries of the matrix for $u_y$ are $1$ modulo
$\varpi^{n-s}$ and the lower left entry lies in $\varpi^{2n-s}\Z_p$.
This gives the claimed coset.

Write $\nu(u_y)=\zeta_\nu^y$ with $\zeta_\nu$ a primitive $p^s$-th
root of unity. For $\zeta$ of order $p^s$ define
\[
 H_\zeta=\sum_{y\bmod p^s}\zeta^y\varrho(n(y/\varpi^s))H .
\]
Translating the sum in \eqref{eq:f1} by $a\in\widehat K^\times$ and
using $\chi_t(u_y)=1$, we obtain
\begin{align*}
 &\Tr_{k'/k_\ell}\left(
 \alpha_{\mathfrak p}^{n}(\chi_t\nu)(a^{-1})
 \nu(\Theta_n(f_{\pi'}^\dagger,\chi_t))\right)\\
 &\qquad=d_\nu\sum_{\tau\in\mathcal D_1}\chi_t(\tau)
       \sum_{y\bmod p^s}\zeta_\nu^y H(x_n(a\tau)n(y/\varpi^s))\\
 &\qquad=d_\nu\sum_{\tau\in\mathcal D_1}\chi_t(\tau)
          H_{\zeta_\nu}(x_n(a\tau)).
\end{align*}

It remains to check that $H_\zeta$ is non-Eisenstein. Using the
invariance of $H$ under $d(\Z_p^\times)$ and summing the additive
characters over the units gives
\begin{align*}
 \sum_{a\in(\Z/p^s\Z)^\times}\varrho(d(a))H_\zeta
 &=p^sH-p^{s-1}\sum_{b\bmod p}\varrho(n(b/\varpi))H\\
 &=p^s(1-p^{-1}\alpha_{\mathfrak p}
             \varrho(d(\varpi^{-1})))H .
\end{align*}
Indeed the coefficient of $\varrho(n(y/\varpi^s))H$ in the first
sum is $p^s\mathbb I_{p^s\mid y}-p^{s-1}\mathbb I_{p^{s-1}\mid y}$.
The last expression is non-Eisenstein by \lmref{L:noneis2}, and
hence so is $H_\zeta$. All these functions have the original Hecke
eigenvalues away from a finite set. Since there are only finitely
many choices of $\zeta$, \corref{C:cornut2} gives a common bound on
$n$ beyond which the trace is nonzero for some $a$. This proves the
assertion for theta elements. The implication for central values is
proved in \thmref{T:split-extension} below.
\end{proof}

\subsection{The normalized central value}
\begin{thm}\label{T:split-extension}
Under the hypotheses of \thmref{T:nonvanmodl}, for every finite-order
$\nu$ of sufficiently large conductor $\mathfrak p^n$ one has
\[
 v_\lambda\left(\frac{L(f/K,\chi_t\nu,k_{mx}/2)}
        {\Omega_{\pi,\mathfrak n_b^-}}\right)
 =2v_\lambda\bigl(\nu(\Theta_n(f_{\pi'}^\dagger,\chi_t))\bigr)=0 .
\]
At $v\mid\mathfrak c^+$ this requires only $\ell\nmid q_v$.
\end{thm}
\begin{proof}
We check that every factor outside the normalized central value in
\eqref{eq:theta-interpolation} is a unit. Here $m=0$, $s=n>0$,
$e_n=1$ and $e_{\mathfrak p}(\pi,\chi_t\nu)=1$.
First, the Eichler mass formula \cite[Corollaire V.2.3]{MR580949}
for right ideal classes, followed by passage to the quotient by the
centre \cite[Theorem 1.1]{Yu:mass}, gives
\[
 m_R=\frac{2D_F^{3/2}}{(2\pi)^{2d}}
     \zeta_F^{\rm fin}(2)\rmN\mathfrak n\,H_R ,
 \qquad \zeta_F^{\rm fin}(2)=\pi^d\zeta_F(2).
\]
Indeed passage to the central quotient divides the ideal-class mass
by the class number of $F$. Thus $A_R=2^{d-1}/D_F$ is a unit since
$\ell\nmid 2D_K$. At $v\mid\ell$ the basis of \S3 shows that
$(\delta/d_{F_v})^2$ generates the relative discriminant locally.
Consequently $\delta$ is a unit, and so is $C_{R,0}$.
The factorials $(k_\sigma/2-1)!$ are units by the weight bound.

The character values, including $\xi_J(\chi_t\nu)$, are roots of
unity. The two roots of the good Hecke polynomial at $\mathfrak p$
are integral with unit product at $\lambda$. In the special case
$\alpha_{\mathfrak p}=\pm1$. Thus $\alpha_{\mathfrak p}$ is a unit
in either case. Finally $\ell\nmid\rmN(\mathfrak p\mathfrak c)$,
and \propref{P:general-split-interpolation} shows explicitly why
no factor $q_v-1$ remains at a split divisor of $\mathfrak c$.
Taking valuations in \eqref{eq:theta-interpolation} gives the first
equality. The theta assertion of \thmref{T:nonvanmodl} gives the second.
\end{proof}

\bibliographystyle{alpha}
\bibliography{JNT_split_branch_v04}

\end{document}